\documentclass[10pt,a4paper,twoside]{article}
\usepackage[a4paper,hmargin=30mm,top=28mm,bottom=27mm,headheight=14pt,headsep=12pt]{geometry}
\usepackage[T1]{fontenc}
\usepackage{lmodern}
\usepackage{amsmath,amssymb,amsthm,mathtools}
\usepackage{microtype,cite,fancyhdr,titlesec,enumitem,needspace,etoolbox}
\usepackage[hidelinks,bookmarksnumbered,hyperfootnotes=false]{hyperref}
\hypersetup{
  pdftitle={Growth BMO spaces and their preduals},
  pdfauthor={Chenglong Fang and Dinghuai Wang},
  pdfkeywords={mean oscillation, Hardy space, real interpolation, fractional integral, Riesz transform, commutator}}
\titleformat{\section}{\large\bfseries}{\thesection}{1em}{}
\titleformat{\subsection}{\normalsize\bfseries}{\thesubsection}{1em}{}
\titlespacing*{\section}{0pt}{3.2ex plus .5ex minus .3ex}{1.6ex}
\titlespacing*{\subsection}{0pt}{2.4ex plus .4ex minus .2ex}{1.1ex}
\setlist[enumerate]{leftmargin=2.6em,label=\textup{(\arabic*)},itemsep=1pt,topsep=4pt,parsep=0pt}
\newtheoremstyle{scmplain}{7pt plus 2pt}{5pt plus 1pt}{\itshape}{}{\bfseries}{.}{.7em}{}
\newtheoremstyle{scmremark}{7pt plus 2pt}{5pt plus 1pt}{}{}{\bfseries}{.}{.7em}{}
\theoremstyle{scmplain}
\newtheorem{theorem}{Theorem}[section]
\newtheorem{lemma}[theorem]{Lemma}
\newtheorem{proposition}[theorem]{Proposition}
\newtheorem{corollary}[theorem]{Corollary}
\theoremstyle{scmremark}
\newtheorem{remark}[theorem]{Remark}
\newtheorem{example}[theorem]{Example}
\renewenvironment{proof}[1][Proof]{\par\pushQED{\qed}\normalfont
  \topsep5pt plus 2pt minus 1pt\trivlist
  \item[\hskip\labelsep\bfseries #1.]\ignorespaces}
  {\popQED\endtrivlist\ignorespacesafterend}
\newcommand{\protectheading}[1]{\BeforeBeginEnvironment{#1}{\par\Needspace{4\baselineskip}}}
\protectheading{theorem}\protectheading{lemma}\protectheading{proposition}
\protectheading{corollary}\protectheading{remark}\protectheading{example}
\numberwithin{equation}{section}
\allowdisplaybreaks[2]
\newcommand{\R}{\mathbb R}
\newcommand{\ind}{\mathbf 1}

\newif\ifmodular
\modularfalse

\begin{document}
\thispagestyle{plain}
\begin{center}
{\LARGE\bfseries Growth BMO spaces and their preduals\par}
\vspace{1.1em}
{\large Chenglong Fang$^{1}$ and Dinghuai Wang$^{2,*}$\par}
\vspace{.7em}
{\small\itshape
$^{1}$School of Mathematics and Statistics, Fuzhou University, Fuzhou, Fujian 350108, China\\
$^{2}$School of Mathematics and Statistics, Anhui Normal University, Wuhu, Anhui 241002, China\par}
\vspace{.35em}
{\small E-mail\quad \href{mailto:clfang@fzu.edu.cn}{clfang@fzu.edu.cn}\qquad
\href{mailto:Wangdh1990@126.com}{Wangdh1990@126.com}\par}
\end{center}
\begingroup
\renewcommand{\thefootnote}{\ensuremath{*}}
\footnotetext{Corresponding author.}
\endgroup
\begingroup\small
\noindent\textbf{Abstract}\quad
Let $\varphi:[1,\infty)\to[1,\infty)$ be a nondecreasing function
with $\varphi(1)=1$. The growth BMO space $\mathrm{BMO}^{(\varphi)}(\R^n)$
consists of the real-valued functions $b\in L^1_{\mathrm{loc}}(\R^n)$,
modulo constants, for which
\[
 \|b\|_{\mathrm{BMO}^{(\varphi)}}:=
 \sup_{1\le p<\infty}\frac{1}{\varphi(p)}
 \sup_Q\left(\frac{1}{|Q|}\int_Q|b(x)-b_Q|^p\,dx\right)^{1/p}
 <\infty ,
\]
where $b_Q$ denotes the average of $b$ over the cube $Q$.
We construct its Hardy predual $H^{(\varphi)}$ and give two
commutator characterizations of growth BMO. Let $I_\alpha$ be the fractional integral of order
$0<\alpha<n$ and let $R_j$ be any fixed Riesz transform. For
$q=n/(n-\alpha)$, we prove that
\[
 \|b\|_{\mathrm{BMO}^{(\varphi)}}
 \simeq \|[b,I_\alpha]\|_{H^{(\varphi)}\to L^{q,\infty}}
 \simeq \sup_{p\ge2}
 \frac{\|[b,R_j]\|_{L^p\to L^p}}
      {p^2\inf_{1\le r\le p}\bigl(\varphi(r)/r\bigr)} .
\]
For $\varphi(p)=p^\beta$, $0\le\beta\le1$, we denote the corresponding
spaces by $\mathrm{BMO}^{(\beta)}$ and $H^{(\beta)}$. We characterize
$H^{(\beta)}$ by atoms with a local $L(\log L)^\beta$ size condition.
For $0<\beta<1$, we obtain the real interpolation identities
\[
 \mathrm{BMO}^{(\beta)}=(L^\infty/\R,\mathrm{BMO})_{\beta,\infty},
 \qquad H^{(\beta)}=(L^1_0,H^1)_{\beta,1},
\]
where $L^1_0$ is the mean-zero subspace of $L^1$.\par
\smallskip
\noindent\textbf{Keywords}\quad BMO, Hardy space, real interpolation, fractional integral, Riesz transform, commutator\par
\smallskip
\noindent\textbf{MSC\,(2020)}\quad 42B30, 42B20, 26A33, 46B70, 47B47\par
\endgroup

\section{Introduction}\label{sec:introduction}

Many endpoint conditions in harmonic analysis involve an essential
supremum on each cube. For a measurable function $g$ on a cube
$Q\subset\R^n$, the normalized $L^p$ averages of $g$ increase to this
supremum as $p\to\infty$. In fact,
\[
 \|g\|_{L^\infty(Q)}
 =\lim_{p\to\infty}\left(\frac{1}{|Q|}\int_{Q}|g(x)|^p\,dx\right)^{1/p}
 =\sup_{1\le p<\infty}\left(\frac{1}{|Q|}\int_{Q}|g(x)|^p\,dx\right)^{1/p}.
\]
We are interested in the endpoint estimates obtained when these averages
are allowed to grow with $p$. Throughout, cubes have sides parallel to
the coordinate axes and $g_Q=|Q|^{-1}\int_Qg(x)\,dx$.

The Muckenhoupt $A_1$ condition gives a first example. Let $w$ be a
locally integrable function on $\R^n$ which is positive almost everywhere.
For $1\le p<\infty$, the $A_{1+1/p}$ characteristic of $w$ is
\[
 [w]_{A_{1+1/p}}
 =\sup_Q w_Q\left(\frac{1}{|Q|}\int_{Q} w(x)^{-p}\,dx\right)^{1/p}
 =\sup_Q\left(\frac{1}{|Q|}\int_{Q}\left(\frac{w_Q}{w(x)}\right)^p\,dx\right)^{1/p}.
\]
Taking the supremum over $p$ and interchanging the two suprema, we obtain
\[
 \sup_{1<r\le2}[w]_{A_r}
 =\sup_{p\ge1}[w]_{A_{1+1/p}}
 =\sup_Q\operatorname*{ess\,sup}_{x\in Q}\frac{w_Q}{w(x)}
 =[w]_{A_1}.
\]
Thus $w\in A_1$ if and only if $[w]_{A_r}$ remains bounded as
$r\downarrow1$. Allowing $[w]_{A_{1+1/p}}$ to grow like a power of $p$,
Wang \cite{WangGrowth} introduced the $A_1$ growth weights. For
$\beta\ge0$, a weight $w$ belongs to $A_1^{(\beta)}$ if
\[
 [w]_{A_1^{(\beta)}}:=
 \sup_{0<\varepsilon\le1}\varepsilon^\beta[w]_{A_{1+\varepsilon}}
 =\sup_{p\ge1}\frac{1}{p^\beta}\sup_Q
 \left(\frac{1}{|Q|}\int_{Q}\left(\frac{w_Q}{w(x)}\right)^p\,dx\right)^{1/p}<\infty .
\]
In particular, $A_1^{(0)}=A_1$, and for every $\beta>0$,
\[
 A_1\subsetneq A_1^{(\beta)}\subsetneq\bigcap_{r>1}A_r .
\]
Wang \cite[Theorem~1.1]{WangGrowth} also characterized $A_1^{(\beta)}$
by a weighted $L(\log L)^\beta$ endpoint estimate for the
uncentered Hardy--Littlewood maximal operator $M$.

We now consider the growth of the $L^p$ averages of $b-b_Q$ as
$p\to\infty$. For a prescribed growth function $\varphi$, we introduce
the space $\mathrm{BMO}^{(\varphi)}$ and its Hardy predual
$H^{(\varphi)}$. We characterize $\mathrm{BMO}^{(\varphi)}$ by a weak
endpoint estimate for $[b,I_\alpha]$ on $H^{(\varphi)}$ and by the
growth of the $L^p$ operator norm of $[b,R_j]$ for a single Riesz
transform $R_j$ (Theorems~\ref{fixed} and~\ref{sharp}).

For a real-valued $b\in L^1_{\mathrm{loc}}(\R^n)$, let
\[
 \omega_p(b)=\sup_Q\left(\frac{1}{|Q|}\int_{Q}|b(x)-b_Q|^p\,dx\right)^{1/p},
 \qquad 1\le p<\infty .
\]
Let $\varphi:[1,\infty)\to[1,\infty)$ be nondecreasing with
$\varphi(1)=1$. We call $\varphi$ a \emph{growth function}. In the
definition of $A_1^{(\beta)}$ we now replace $w_Q/w$ by $b-b_Q$
and $p^\beta$ by $\varphi(p)$. This leads to the \emph{growth BMO space}
$\mathrm{BMO}^{(\varphi)}(\R^n)$ of all such functions $b$, modulo
constants, for which
\begin{equation}\label{growth}
 \|b\|_{\mathrm{BMO}^{(\varphi)}}:=
 \sup_{p\ge1}\frac{\omega_p(b)}{\varphi(p)}
 =\sup_{p\ge1}\frac{1}{\varphi(p)}\sup_Q
 \left(\frac{1}{|Q|}\int_{Q}|b(x)-b_Q|^p\,dx\right)^{1/p}<\infty .
\end{equation}
For $\varphi(p)=p^\beta$ we write $\mathrm{BMO}^{(\beta)}$.

The classical $\mathrm{BMO}$ norm is $\omega_1(b)$. By the
John--Nirenberg inequality \cite{JohnNirenberg},
\begin{equation}\label{introjn}
 \omega_1(b)\le\omega_p(b)\le C_n p\,\omega_1(b),\qquad 1\le p<\infty .
\end{equation}
For each fixed $p$, the condition $\omega_p(b)<\infty$ therefore
characterizes $\mathrm{BMO}$. Condition \eqref{growth} distinguishes
functions in $\mathrm{BMO}$ by the rate at which $\omega_p(b)$ grows
as $p\to\infty$. In particular,
\[
 L^\infty/\R=\mathrm{BMO}^{(0)}
 \subseteq\mathrm{BMO}^{(\varphi)}
 \subseteq\mathrm{BMO}^{(1)}=\mathrm{BMO}.
\]
For $0<\beta\le1$, the bound $\omega_p(b)\lesssim p^\beta$ for all
$p\ge1$ is equivalent to the existence of a constant $A>0$ such that
\[
 \frac{|\{x\in Q:|b(x)-b_Q|>t\}|}{|Q|}
 \le 2\exp\left[-(t/A)^{1/\beta}\right]
 \qquad(t>0)
\]
on every cube $Q$. Thus $\mathrm{BMO}^{(\beta)}=\mathrm{Osc}(\exp L^{1/\beta})$
with equivalent norms (Propositions~\ref{prop:growth-jn} and~\ref{prop:endpoints}).

It follows from \eqref{growth} that
$\varphi_1\lesssim\varphi_2$ implies
$\mathrm{BMO}^{(\varphi_1)}\subseteq\mathrm{BMO}^{(\varphi_2)}$.
To obtain a necessary condition, we use the comparison
$\omega_p(b)\lesssim_n(p/r)\omega_r(b)$ for $1\le r\le p$
(Lemma~\ref{lem:comparison}). Taking the infimum over $r$ leads to
the envelope
\begin{equation}\label{envelope}
 \widetilde{\varphi}(p)=p\inf_{1\le r\le p}\frac{\varphi(r)}{r},
 \qquad p\ge1 .
\end{equation}
In particular, $\widetilde{\varphi}=\varphi$ whenever
$p\mapsto\varphi(p)/p$ is nonincreasing. The comparison in the
following theorem is uniform in $p$.

\begin{theorem}\label{embed}
Let $\varphi_1$ and $\varphi_2$ be growth functions. Then
\begin{equation}\label{incBMO}
 \mathrm{BMO}^{(\varphi_1)}\subseteq\mathrm{BMO}^{(\varphi_2)}
 \quad\Longleftrightarrow\quad
 \widetilde{\varphi}_1(p)\lesssim\widetilde{\varphi}_2(p)
 \quad\text{for all }p\ge1 .
\end{equation}
\end{theorem}

We next turn to Hardy spaces. A basic example of their role in endpoint
estimates is the boundedness of the Riesz transforms from $H^1(\R^n)$
to $L^1(\R^n)$. Fefferman's duality theorem \cite{Fefferman,FeffermanStein} identifies
$(H^1)^*$ with $\mathrm{BMO}$. The atomic decomposition of $H^1$
\cite{CoifmanHardy,CoifmanWeiss,Latter} allows one to see this duality
on a single cube. Indeed, a $(1,\infty)$-atom $a$ supported in $Q$
satisfies $\int_Q a=0$ and $\|a\|_\infty\le |Q|^{-1}$. Consequently,
\[
 \left|\int_Q a(x)b(x)\,dx\right|
 =\left|\int_Q a(x)(b(x)-b_Q)\,dx\right|
 \le\frac{1}{|Q|}\int_{Q}|b(x)-b_Q|\,dx .
\]
We use the atomic norm on $H^1$ given by these atoms.

Dachun Yang and his collaborators have developed the atomic theory and
duality of Hardy spaces in several settings. Yang \cite{YangLocal}
studied local Hardy and BMO spaces for measures satisfying a polynomial
growth condition. For the corresponding global theory and applications
to singular integrals, see Yang, Yang and Hu \cite{YYH}. He et al.
\cite{HeHanLi} obtained maximal function and atomic characterizations of
Hardy spaces on spaces of homogeneous type. In the Musielak--Orlicz
setting, Liang and Yang \cite{LiangYang} identified the duals of a class
of Hardy spaces with Campanato spaces and established a John--Nirenberg
inequality for the latter. See also \cite{LiangHuangYang,YangLiangKy,YangYangLocal}.

Sawano, Ho, D.~Yang and S.~Yang \cite{SawanoHoYY} established atomic
and molecular characterizations of Hardy spaces associated with ball
quasi-Banach function spaces. Under suitable assumptions on the
underlying function space, Zhang et al. \cite{ZHYY} identified their
duals with ball Campanato-type spaces. Yan et al. \cite{YHYY} obtained
atomic decompositions and duality on spaces of homogeneous type.
For the corresponding weak Hardy spaces and real interpolation, see
\cite{ZWYY,WYYZ}. Chen, Jia and Yang \cite{CJY} used the atomic and
molecular characterizations to study boundedness of fractional integrals
between such Hardy spaces.

Of particular relevance to our problem are the atomic spaces between
$H^1$ and $L^1$ studied by Sweezy \cite{Sweezy} and by Abu-Shammala and
Torchinsky \cite{AT}. In several settings with non-doubling measures,
Liu, Dachun Yang and Dongyong Yang \cite{LYY} proved, in their notation, that
\[
 (X_s(\mathcal Y))^*=\mathrm{BMO}(\mathcal Y,s)\quad(0<s<\infty),
 \qquad X_s(\mathcal Y)=H^1(\mathcal Y)\quad(0<s\le1).
\]
They also showed that a linear operator of weak type $(1,1)$ which maps
$H^1$ boundedly into $L^1$ maps $X_r$ into the Lorentz space $L^{1,s}$
for $1<r<s\le\infty$.

For an arbitrary growth function $\varphi$, the normalization of an atom
is suggested by the pairing with $\mathrm{BMO}^{(\varphi)}$.
Let $p'$ be the conjugate exponent of $p$, with $1'=\infty$.
If $a$ is supported in $Q$ and $\int_Q a=0$, then
\begin{align*}
 \left|\int_Q ab\right|
 &\le \|a\|_{L^{p'}(Q)}
       \left(\int_Q|b(x)-b_Q|^p\,dx\right)^{1/p}\\
 &\le |Q|^{1/p}\varphi(p)\|a\|_{L^{p'}(Q)}
             \|b\|_{\mathrm{BMO}^{(\varphi)}} .
\end{align*}
Accordingly, we call a function $a$ a \emph{$\varphi$-atom}, or a
moment atom, if for some cube $Q$ and some $1\le p<\infty$,
\begin{equation}\label{ma}
 \operatorname{supp}a\subset Q,\qquad
 \int_Q a(x)\,dx=0,\qquad
 \|a\|_{L^{p'}(Q)}\le\frac{1}{|Q|^{1/p}\varphi(p)} .
\end{equation}
The norm in \eqref{ma} is taken with respect to Lebesgue measure.
Both $Q$ and $p$ may vary from atom to atom.

The \emph{growth Hardy space} $H^{(\varphi)}(\R^n)$ consists of all
$f\in L^1(\R^n)$ of the form
\[
 f=\sum_{j=1}^\infty\lambda_j a_j\quad\text{in }L^1(\R^n),\qquad
 \sum_{j=1}^\infty|\lambda_j|<\infty ,
\]
where each $a_j$ is a $\varphi$-atom. We set
\[
 \|f\|_{H^{(\varphi)}}=
 \inf\left\{\sum_{j=1}^\infty|\lambda_j|:
                  f=\sum_{j=1}^\infty\lambda_j a_j\right\},
\]
where the infimum is taken over all such representations.
Every $(1,\infty)$-atom satisfies \eqref{ma} with $p=1$, and each
$\varphi$-atom satisfies
$\|a\|_1\le |Q|^{1/p}\|a\|_{p'}\le1/\varphi(p)\le1$. Hence
\[
 H^1\subseteq H^{(\varphi)}\subseteq L^1_0,\qquad
 L^1_0=\left\{f\in L^1(\R^n):\int_{\R^n}f=0\right\}.
\]
Let $\mathcal D_0$ denote the bounded, compactly supported functions in
$L^1_0$. The next theorem identifies the dual of $H^{(\varphi)}$ and
shows that the inclusions in Theorem~\ref{embed} are reversed on the
Hardy spaces.

\begin{theorem}\label{general}
For every growth function $\varphi$, $H^{(\varphi)}$ is a Banach space
and $\mathcal D_0$ is dense in $H^{(\varphi)}$. Under the pairing
$\Lambda_b(f)=\int_{\R^n}fb$ on $\mathcal D_0$,
\[
 (H^{(\varphi)})^*=\mathrm{BMO}^{(\varphi)},\qquad
 \tfrac12\|b\|_{\mathrm{BMO}^{(\varphi)}}\le\|\Lambda_b\|
 \le\|b\|_{\mathrm{BMO}^{(\varphi)}} .
\]
Moreover, for any two growth functions $\varphi_1$ and $\varphi_2$,
\[
 H^{(\varphi_2)}\subseteq H^{(\varphi_1)}
 \quad\Longleftrightarrow\quad
 \mathrm{BMO}^{(\varphi_1)}\subseteq\mathrm{BMO}^{(\varphi_2)}
 \quad\Longleftrightarrow\quad
 \widetilde{\varphi}_1\lesssim\widetilde{\varphi}_2 .
\]
\end{theorem}

When $\varphi(p)=p^\beta$, we write $H^{(\beta)}$ for $H^{(\varphi)}$.
For $0\le\beta\le1$ the atoms of $H^{(\beta)}$ can also be described
by a local $L(\log L)^\beta$ condition. Let
$\Phi_\beta(t)=t[\log(e+t)]^\beta$ for $t\ge0$. For a Young function
$\Phi$, we use the normalized Luxemburg norm
\[
 \|g\|_{\Phi,Q}=\inf\left\{\lambda>0:
 \frac{1}{|Q|}\int_Q\Phi\left(\frac{|g(x)|}{\lambda}\right)\,dx\le1\right\}.
\]
By Corollary~\ref{main:momentatoms}, we obtain the same space
$H^{(\beta)}$ with an equivalent norm if we replace \eqref{ma} by
\[
 \operatorname{supp}a\subset Q,\qquad \int_Qa(x)\,dx=0,\qquad
 |Q|\,\|a\|_{\Phi_\beta,Q}\le1 .
\]
At $\beta=0$, the size condition reduces to $\|a\|_1\le1$, and at $\beta=1$ the local
$L\log L$ condition and cancellation recover $H^1$. More precisely,
\[
 H^{(0)}=L^1_0,\qquad
 H^{(\beta_2)}\subsetneq H^{(\beta_1)}
 \quad(0\le\beta_1<\beta_2\le1),\qquad H^{(1)}=H^1 .
\]
The Orlicz condition is local. A global $L^{\Phi_\beta}(\R^n)$ condition
on the grand maximal function of $f$ would imply $f\in H^1$, since
$\Phi_\beta(t)\ge t$. The atomic condition above allows all of
$H^{(\beta)}$, which strictly contains $H^1$ for $0\le\beta<1$.

In the notation of Abu-Shammala and Torchinsky \cite[Section~2]{AT},
$H^{(\beta)}=X_s$ with equivalent norms when
$\beta=1/s$ and $1\le s\le\infty$. We identify both families by real
interpolation. We use the convention
\[
 K(p,f;X_0,X_1)=\inf_{f=f_0+f_1}
   \big(\|f_0\|_{X_0}+p\|f_1\|_{X_1}\big),\qquad p>0,
\]
and write $K(p,b)=K(p,b;L^\infty/\R,\mathrm{BMO})$,
where $\|h\|_{L^\infty/\R}=\inf_{c\in\R}\|h-c\|_\infty$.

\begin{theorem}\label{thm:real-interpolation}
Let $0<\beta<1$. Then, with equivalent norms,
\[
 \mathrm{BMO}^{(\beta)}=(L^\infty/\R,\mathrm{BMO})_{\beta,\infty},
 \qquad H^{(\beta)}=(L^1_0,H^1)_{\beta,1}.
\]
\end{theorem}

The first identity follows from $\omega_p(b)\simeq_n K(p,b)$ for $p\ge1$.
For the second, we compare the dual norms on $\mathcal D_0$ and pass
to the completions. The same argument gives a decomposition of
$H^{(\varphi)}$ for arbitrary growth functions
(Corollary~\ref{predualdecomp}).

We next consider endpoint estimates. For $0<\alpha<n$, set
$q=n/(n-\alpha)$ and define the fractional integral and the Riesz transforms by
\[
 I_\alpha f(x)=\int_{\R^n}\frac{f(y)}{|x-y|^{n-\alpha}}\,dy,\qquad
 R_j f(x)=c_n\operatorname{p.v.}\int_{\R^n}
          \frac{x_j-y_j}{|x-y|^{n+1}}f(y)\,dy,
\]
where $1\le j\le n$ and $c_n=\Gamma((n+1)/2)/\pi^{(n+1)/2}$.
When $n=1$, $R_1$ is the Hilbert transform $H$.
The classical estimates \cite{CoifmanWeiss,FeffermanStein,SteinWeiss} are
\begin{equation}\label{endpointsintro}
 R_j:H^1\to L^1,\qquad I_\alpha:H^1\to L^q.
\end{equation}
The two estimates behave differently when $H^1$ is replaced by
$H^{(\varphi)}$. For every fixed $j$, Proposition~\ref{rieszendpoint} gives
\begin{equation}\label{introR}
 R_j:H^{(\varphi)}\to L^1
 \quad\Longleftrightarrow\quad
 \inf_{p\ge1}\frac{\varphi(p)}{p}>0
 \quad\Longleftrightarrow\quad H^{(\varphi)}=H^1.
\end{equation}
For $I_\alpha$ the largest admissible domain in this family is
$H^{(1/q)}$, which strictly contains $H^1$.

To state the corresponding result for Orlicz atoms, let $\Phi$ be a finite
Young function, that is, a finite, nondecreasing convex function on
$[0,\infty)$ with $\Phi(0)=0$ and $\lim_{u\to\infty}\Phi(u)=\infty$.
Suppose that $\Phi(u)\ge u$ for $u\ge0$. As in the power case,
a $\Phi$-atom on $Q$ is supported in $Q$, has integral zero and
satisfies $|Q|\|a\|_{\Phi,Q}\le1$.
We denote by $H[\Phi]$ the space of $L^1$ sums of these atoms with
absolutely summable coefficients, equipped with the same infimum norm as
above. In particular, Theorem~\ref{canonicalatoms} gives
\begin{equation}\label{canonical}
 H^{(\varphi)}=H[\Phi_\varphi],\qquad
 \Phi_\varphi(u)=\int_0^u\widetilde{\varphi}\big(\log(e+v)\big)\,dv .
\end{equation}

\begin{theorem}\label{thm:fractional}
Let $0<\alpha<n$ and $q=n/(n-\alpha)$. For every growth function $\varphi$,
\begin{equation}\label{eq:I-norm}
 \|I_\alpha\|_{H^{(\varphi)}\to L^q}
 \simeq_{n,\alpha}\sup_{p\ge1}\frac{p^{1/q}}{\varphi(p)} .
\end{equation}
For every finite Young function $\Phi$ satisfying $\Phi(u)\ge u$ for $u\ge0$,
\begin{equation}\label{eq:I-Young}
 I_\alpha:H[\Phi]\to L^q
 \quad\Longleftrightarrow\quad
 \Phi(u)\gtrsim u[\log(e+u)]^{1/q}\quad\text{for all sufficiently large }u .
\end{equation}
\end{theorem}

We now turn to two characterizations of $\mathrm{BMO}^{(\varphi)}$
by commutators. For a linear operator $T$, write
$[b,T]f=bTf-T(bf)$. For $f\in\mathcal D_0$, the cancellation
$\int f=0$ improves the decay of $I_\alpha f$ at infinity. In the
expansion of $I_\alpha(bf)$, the coefficient of $|x|^{\alpha-n}$
is the pairing $\int bf$ from Theorem~\ref{general}.

Chanillo \cite{Chanillo} proved the $L^p$ to $L^r$ bound for
$[b,I_\alpha]$ when $b\in\mathrm{BMO}$, $1<p<n/\alpha$ and
$1/r=1/p-\alpha/n$. At the Hardy endpoint, Ky
\cite[Corollary~8.1 and Theorem~8.2]{KyBilinear} obtained a weak
estimate on $H^1$ and a strong estimate on a space depending on $b$.
For related characterizations of Musielak--Orlicz $\mathrm{BMO}$ spaces
by commutators of Riesz potentials, see Han et al. \cite{HHSW}.
The modular endpoint inequality of Cruz-Uribe and Fiorenza \cite{CF}
does not characterize $\mathrm{BMO}$, as shown by Wen and Wu \cite{WW}.
We fix the domain $H^{(\varphi)}$ and determine all admissible symbols.
We use $\|g\|_{q,\infty}=\sup_{\lambda>0}\lambda
|\{x:|g(x)|>\lambda\}|^{1/q}$.

\Needspace{10\baselineskip}
\begin{theorem}\label{fixed}
Let $\varphi$ be a growth function, $0<\alpha<n$, $q=n/(n-\alpha)$
and $b\in L^1_{\mathrm{loc}}(\R^n)$. The commutator $[b,I_\alpha]$,
initially defined on $\mathcal D_0$, extends to a bounded operator
from $H^{(\varphi)}$ to $L^{q,\infty}$ if and only if
$b\in\mathrm{BMO}^{(\varphi)}$. In this case,
\begin{equation}\label{eq:weak-equivalence}
 \|[b,I_\alpha]\|_{H^{(\varphi)}\to L^{q,\infty}}
 \simeq_{n,\alpha}\|b\|_{\mathrm{BMO}^{(\varphi)}} .
\end{equation}
Moreover, $[b,I_\alpha]:H^{(\varphi)}\to L^q$ is bounded if and only
if $b$ is constant almost everywhere.
\end{theorem}

The necessity in Theorem~\ref{fixed} requires no assumption on the
growth of $b$ at infinity. We first test on functions with vanishing
first moments to determine $b$ up to an affine function. Dilations
then rule out the linear term.

Our second characterization concerns a single Riesz transform.
Coifman, Rochberg and Weiss \cite{CRW} characterized $\mathrm{BMO}$
by the boundedness of commutators with Riesz transforms. For quantitative and two-weight estimates, see
\cite{Bloom,ChungPerePerales,HolmesLaceyWick,LernerLoristOmbrosi}.
We ask how the dependence of the norm on $p$ determines the oscillation of the
symbol. For $p\ge2$, the quotient
$\|[b,R_j]\|_{L^p\to L^p}/p$ gives, up to dimensional constants, the
$L^p$ mean oscillation of $b$ at the \emph{same} exponent $p$.

\Needspace{13\baselineskip}
\begin{theorem}\label{sharp}
Fix $1\le j\le n$. Let $1<p<\infty$, $s=\max\{p,p'\}$ and
$b\in\mathrm{BMO}(\R^n)$. Then
\begin{equation}\label{profile}
 \|[b,R_j]\|_{L^p\to L^p}
 \simeq_n s\,\omega_s(b)\simeq_n s\,K(s,b).
\end{equation}
For every growth function $\varphi$ and every
$b\in L^1_{\mathrm{loc}}(\R^n)$,
\begin{equation}\label{readgrowth}
 \|b\|_{\mathrm{BMO}^{(\varphi)}}
 \simeq_n\sup_{p\ge2}
 \frac{\|[b,R_j]\|_{L^p\to L^p}}{p\,\widetilde{\varphi}(p)} ,
\end{equation}
where either side is finite if and only if the other is finite.
\end{theorem}

For $p\ge2$ the factor $p$ in the lower bound comes from integrating
the Riesz kernel on a cone with radii $a$ and $ae^p$. Its radial integral is
$\int_a^{ae^p}dr/r=p$, while the $L^p$ norm of the indicator of the
cone is at most $C_n a^{n/p}$. A median of $b$ on this cone gives the
factor $\omega_p(b)$. The upper bound holds for Calder\'on--Zygmund
operators with Dini-continuous kernels (Corollary~\ref{cor:dini}).

For every growth function $\varphi$ and each fixed $1\le j\le n$,
\eqref{eq:weak-equivalence} and \eqref{readgrowth} together give
\[
 \|b\|_{\mathrm{BMO}^{(\varphi)}}
 \simeq_{n,\alpha}\|[b,I_\alpha]\|_{H^{(\varphi)}\to L^{q,\infty}}
 \simeq_{n,\alpha}\sup_{p\ge2}
 \frac{\|[b,R_j]\|_{L^p\to L^p}}{p\,\widetilde{\varphi}(p)} .
\]
In particular, if $\varphi(p)=p^\beta$ with $0\le\beta\le1$, the
denominator is $p^{1+\beta}$.

\Needspace{11\baselineskip}
\section{Mean oscillation and growth functions}\label{sec:oscillation}

Unless otherwise stated, all functions are real-valued.
We identify functions that agree almost everywhere. The symbol $\ind_E$
denotes the indicator of $E$. We write $c_Q$ and $\ell(Q)$ for the center
and side length of $Q$, and $\lambda Q$ for its concentric dilate by
$\lambda>0$. We write $A\lesssim B$ if $A\le CB$, and $A\simeq B$
if $A\lesssim B$ and $B\lesssim A$. Subscripts indicate the dependence of
the constants. In particular, constants indexed only by $n$ are uniform
in the exponents and the growth functions. An arrow between function
spaces denotes boundedness. We assign norm $+\infty$ to an unbounded
operator or a function outside the indicated space.

\subsection{Comparison of mean oscillations}

We use repeatedly the following elementary estimate. If $\mu$ is a
probability measure, $u\in L^1(\mu)$, $1\le p<\infty$ and $c$ is a constant, then
\begin{equation}\label{eq:center}
 \left\|u-\int u\,d\mu\right\|_{L^p(\mu)}
 \le\|u-c\|_{L^p(\mu)}+\left|\int(u-c)\,d\mu\right|
 \le2\|u-c\|_{L^p(\mu)}.
\end{equation}

\begin{lemma}\label{lem:comparison}
If $b\in\mathrm{BMO}$ and $1\le r\le p<\infty$, then
\begin{equation}\label{eq:moment-comparison}
 \omega_r(b)\le\omega_p(b)\le C_n\frac{p}{r}\,\omega_r(b).
\end{equation}
More precisely, if $\omega_r(b)>0$ and $\lambda=r/(2^{n+1}e\,\omega_r(b))$, then
\begin{equation}\label{singleexp}
 \frac{1}{|Q|}\int_{Q} e^{\lambda|b-b_Q|}\,dx\le e^{2r}
\end{equation}
for every cube $Q$.
\end{lemma}
\begin{proof}
The first inequality in \eqref{eq:moment-comparison} follows from
H\"older's inequality on $(Q,dx/|Q|)$. We may suppose that
$\omega_r(b)>0$. Fix a cube $Q$. Beginning with $P=Q$, select the maximal
dyadic subcubes $D$ of $P$ satisfying
\[
 \frac{1}{|D|}\int_{D}|b-b_P|^r\,dx>(e\,\omega_r(b))^r .
\]
They are disjoint, and
\[
 \sum_D|D|\le(e\,\omega_r(b))^{-r}\int_P|b-b_P|^r\,dx
 \le e^{-r}|P|.
\]
The dyadic parent $\widehat D$ fails the selection condition. Hence
\[
 |b_D-b_P|
 \le\left(\frac{1}{|D|}\int_{D}|b-b_P|^r\,dx\right)^{1/r}
 \le 2^{n/r}\left(\frac{1}{|\widehat D|}\int_{\widehat D}|b-b_P|^r\,dx\right)^{1/r}
 \le 2^{n/r}e\,\omega_r(b).
\]
Off the selected cubes, $|b-b_P|\le e\,\omega_r(b)$ almost everywhere
by differentiation. Repeat the construction in each $D$ with $b_D$ in
place of $b_P$. If $G_k$ is the union of the cubes of generation $k$,
then $G_0=Q$ and $|G_k|\le e^{-kr}|Q|$. For almost every
$x\in G_k\setminus G_{k+1}$ the chain $Q=P_0\supset\cdots\supset P_k\ni x$
gives
\[
 |b(x)-b_Q|\le |b(x)-b_{P_k}|+\sum_{i=1}^k|b_{P_i}-b_{P_{i-1}}|
 \le (k+1)2^ne\,\omega_r(b).
\]
Since $|\bigcap_k G_k|=0$, we obtain
\[
 \frac{1}{|Q|}\int_{Q} e^{\lambda|b-b_Q|}\,dx
 \le \sum_{k=0}^\infty e^{-kr+(k+1)r/2}
 =\frac{e^{r/2}}{1-e^{-r/2}}\le e^{2r}.
\]
For $u\ge0$, $u^pe^{-\lambda u}\le(p/(e\lambda))^p$. Thus
\[
 \left(\frac{1}{|Q|}\int_{Q}|b-b_Q|^p\,dx\right)^{1/p}
 \le\frac{p}{e\lambda}
      \left(\frac{1}{|Q|}\int_{Q} e^{\lambda|b-b_Q|}\,dx\right)^{1/p}
 \le 2^{n+1}e^{2r/p}\frac p r\,\omega_r(b).
\]
Taking the supremum over $Q$ proves \eqref{eq:moment-comparison}.
\end{proof}

\begin{lemma}\label{regular}
The envelope $\widetilde\varphi$ is nondecreasing and
$p\mapsto\widetilde\varphi(p)/p$ is nonincreasing. For $p\ge1$,
\begin{align}
 1\le\widetilde\varphi(p)&\le\min\{p,\varphi(p)\},\label{cap}\\
 \omega_p(b)&\le C_n\widetilde\varphi(p)\|b\|_{\mathrm{BMO}^{(\varphi)}}
 \qquad(b\in\mathrm{BMO}^{(\varphi)}).\label{self}
\end{align}
\end{lemma}
\begin{proof}
For $1\le r\le p$, consider the terms $p\varphi(u)/u$ in
\eqref{envelope}. If $u\le r$, then $p\varphi(u)/u\ge\widetilde\varphi(r)$.
If $r<u\le p$, then $p\varphi(u)/u\ge\varphi(r)\ge\widetilde\varphi(r)$.
This proves monotonicity. The quotient $\widetilde\varphi(p)/p$ decreases
because the interval of minimization increases. The choices $u=1,p$
give the upper bounds in \eqref{cap}, and $p\varphi(u)/u\ge1$ gives the
lower bound. Finally, Lemma~\ref{lem:comparison} yields
\[
 \omega_p(b)\le C_n\inf_{1\le r\le p}\frac p r\,\omega_r(b)
 \le C_n\|b\|_{\mathrm{BMO}^{(\varphi)}}
       p\inf_{1\le r\le p}\frac{\varphi(r)}r .
\]
This is \eqref{self}.
\end{proof}

It follows that $\widetilde\varphi(up)\le u\widetilde\varphi(p)$ for
$u,p\ge1$. Moreover, if $\psi\le\varphi$ and $\psi(p)/p$ is nonincreasing,
then $\psi(p)\le p\varphi(r)/r$ whenever $1\le r\le p$.
Thus $\psi\le\widetilde\varphi$. In particular, taking the envelope
twice gives the same function.

\Needspace{8\baselineskip}
\subsection{Sharpness and embeddings}

We first record a family of symbols that will also be used to test
commutator estimates.

\begin{example}\label{ex:strict}
Write $\log^+t=\max\{0,\log t\}$ for $t>0$ and $\log^+0=0$.
For $0<\delta\le1$, define
\[
 b_\delta(x)=\left[\log^+\left(\frac1{|x_1|}\right)\right]^\delta,
 \qquad x_1\ne0.
\]
Set $b_\delta=0$ on $x_1=0$. Then $b_\delta\in\mathrm{BMO}^{(\delta)}$, but
$b_\delta\notin\mathrm{BMO}^{(\beta)}$ for every $0\le\beta<\delta$.
In particular it is unbounded.

Integration in the last $n-1$ variables reduces the estimate to intervals. Write $b(x)=\log^+(1/|x|)$ and
let $J$ be an interval of length $\ell$. If $\operatorname{dist}(J,0)\ge\ell$, choose $c=\inf_J
b$. The ratio of the largest to the smallest distance from $J$ to the origin is at most two, so
$|b-c|\le\log2$ on $J$. If $\operatorname{dist}(J,0)<\ell$, then $J\subset(-2\ell,2\ell)$. In this
case take $c=\log^+(1/\ell)$. The positive-part map is $1$-Lipschitz. For $x\in J\setminus\{0\}$
and $s\ge0$,
\[
 |b(x)-c|\le\log2+\log^+(\ell/|x|)
 \;\text{and}\;
 \frac{|\{v\in J:0<|v|<\ell e^{-s}\}|}{|J|}
 \le\min\{1,2e^{-s}\}.
\]
In either case the distribution bound integrates to
$(|J|^{-1}\int_J|b-c|^p)^{1/p}\le C p$ for $p\ge1$.
If $0<\delta\le1$, the map $a\mapsto a^\delta$ is H\"older continuous of order $\delta$ on
$[0,\infty)$ with constant one. Consequently,
\[
 \left(\frac1{|J|}\int_J|b^\delta-c^\delta|^p\,dx\right)^{1/p}
 \le C_\delta p^\delta.
\]
When $\delta p<1$, use the $L^1$ estimate before raising to
the power $\delta$. Replacing $c^\delta$ by the average costs
at most a factor two.

On $Q=(0,1)^n$ one has
\[
 \frac{1}{|Q|}\int_{Q} b_\delta^p\,dx=\Gamma(\delta p+1)
 \quad\text{and}\quad
 (b_\delta)_Q=\Gamma(\delta+1).
\]
The reverse triangle inequality and Stirling's formula give
\[
 \|b_\delta-(b_\delta)_Q\|_{L^p(Q)}
 \ge\Gamma(\delta p+1)^{1/p}-\Gamma(\delta+1)
 \sim(\delta p/e)^\delta \qquad(p\to\infty).
\]
In particular, on the unit cube,
\[
 \left(\frac{1}{|Q|}\int_{Q}
 |b_\delta-(b_\delta)_Q|^p\,dx\right)^{1/p}
 \ge c_\delta p^\delta
\]
for sufficiently large $p$. For the remaining exponents use
$\omega_p(b_\delta)\ge\omega_1(b_\delta)>0$. Thus
$\omega_p(b_\delta)\simeq_\delta p^\delta$ for all $p\ge1$.
\end{example}

\begin{lemma}\label{cut}
For each growth function $\varphi$ and $p\ge1$, set
\[
 B_p(x)=\frac{\widetilde{\varphi}(p)}p
       \min\{\log^+(1/|x_1|),p\}\quad(x_1\ne0),\qquad
 B_p(x)=0\quad(x_1=0).
\]
Then $\|B_p\|_{\mathrm{BMO}^{(\varphi)}}\le C_n$.
If $p\ge2$, then $\omega_p(B_p)\ge(2e)^{-1}\widetilde{\varphi}(p)$.
\end{lemma}
\begin{proof}
Let $g=b_1$ in Example~\ref{ex:strict} and set $F_p(u)=\min\{u,p\}$.
Since $F_p$ is $1$-Lipschitz, \eqref{eq:center} gives, for $r\ge1$,
\begin{align*}
 \left(\frac{1}{|Q|}\int_{Q} |F_p(g)-(F_p(g))_Q|^r\right)^{1/r}
 &\le2\left(\frac{1}{|Q|}\int_{Q} |F_p(g)-F_p(g_Q)|^r\right)^{1/r}\\
 &\le2\left(\frac{1}{|Q|}\int_{Q} |g-g_Q|^r\right)^{1/r}\le C_n r.
\end{align*}
Since $0\le F_p(g)\le p$, the left-hand side is also at most $p$.
By Lemma~\ref{regular},
\[
 \omega_r(B_p)\lesssim_n\frac{\widetilde\varphi(p)}p\min\{r,p\}
 \le\widetilde\varphi(r)\le\varphi(r).
\]
For $r\le p$ we used the monotonicity of $\widetilde\varphi(r)/r$,
and for $r\ge p$ we used the monotonicity of $\widetilde\varphi$.
On $Q=(0,1)^n$ we have
\[
 (B_p)_Q\le\frac{\widetilde\varphi(p)}p\int_0^1\log(1/u)\,du
 =\frac{\widetilde\varphi(p)}p .
\]
On the subset where $0<x_1<e^{-p}$, $B_p=\widetilde\varphi(p)$. Thus
\[
 \omega_p(B_p)\ge e^{-1}\big(\widetilde\varphi(p)-(B_p)_Q\big)
 \ge(2e)^{-1}\widetilde\varphi(p),\qquad p\ge2. \qedhere
\]
\end{proof}
\begin{proof}[Proof of Theorem~\ref{embed}]
Assume first that $\widetilde{\varphi}_1\le A\widetilde{\varphi}_2$.
By \eqref{self}, for $b\in\mathrm{BMO}^{(\varphi_1)}$ and every $p\ge1$,
\[
 \omega_p(b)
 \le C_n\widetilde{\varphi}_1(p)\|b\|_{\mathrm{BMO}^{(\varphi_1)}}
 \le C_n A\varphi_2(p)\|b\|_{\mathrm{BMO}^{(\varphi_1)}} .
\]
Dividing by $\varphi_2(p)$ and taking the supremum over $p$ gives the
desired inclusion.

Conversely, suppose that
$\mathrm{BMO}^{(\varphi_1)}\subseteq\mathrm{BMO}^{(\varphi_2)}$.
This inclusion is continuous. Indeed, fix a cube $Q_0$ and normalize
each representative by $b_{Q_0}=0$. For every cube $R\supset Q_0$,
\[
 \frac{1}{|R|}\int_{R} |b|\le \frac{1}{|R|}\int_{R} |b-b_R|+|b_R-b_{Q_0}|
 \le \left(1+\frac{|R|}{|Q_0|}\right)\omega_1(b).
\]
Hence convergence in either norm implies convergence in
$L^1_{\mathrm{loc}}$. Both spaces are complete by
Proposition~\ref{prop:banach} below, so the closed graph theorem applies.
Let $A$ denote the norm of the inclusion. For $p\ge2$ take $B_p$ from
Lemma~\ref{cut} with $\varphi=\varphi_1$. By that lemma and \eqref{self},
\begin{align*}
 \widetilde{\varphi}_1(p)
 &\le 2e\,\omega_p(B_p)
 \le C_n\widetilde{\varphi}_2(p)\|B_p\|_{\mathrm{BMO}^{(\varphi_2)}}\\
 &\le C_n A\widetilde{\varphi}_2(p)
                \|B_p\|_{\mathrm{BMO}^{(\varphi_1)}}
 \le C'_n A\widetilde{\varphi}_2(p).
\end{align*}
For $1\le p<2$ use $1\le\widetilde{\varphi}_i(p)\le2$.
This proves \eqref{incBMO}.
\end{proof}

We record two estimates from the proof for use in
Sections~\ref{sec:fractional-comm} and~\ref{sec:commutators}.
The indicator of a half-space has growth BMO norm between $1/2$ and $1$
for every growth function. Indeed, on a cube bisected by the boundary
its mean oscillation is $1/2$ at every exponent. Thus the norm of any
bounded inclusion above is at least $1/2$. Together with the estimates
for $B_p$, this gives
\begin{equation}\label{embednorm}
 \|\mathrm{Id}:\mathrm{BMO}^{(\varphi_1)}\to\mathrm{BMO}^{(\varphi_2)}\|
 \simeq_n\sup_{p\ge1}
       \frac{\widetilde{\varphi}_1(p)}{\widetilde{\varphi}_2(p)} .
\end{equation}
Similarly, \eqref{self} gives the upper bound in
\begin{equation}\label{optimalmoment}
 \sup_{\|b\|_{\mathrm{BMO}^{(\varphi)}}\le1}\omega_p(b)
 \simeq_n\widetilde{\varphi}(p),\qquad p\ge1 .
\end{equation}
The lower bound follows by testing with the half-space indicator for
$1\le p<2$ and with a normalized $B_p$ for $p\ge2$. In particular,
$\mathrm{BMO}^{(\varphi)}=\mathrm{BMO}^{(\widetilde\varphi)}$ with
equivalent norms, by \eqref{self} and $\widetilde\varphi\le\varphi$.

\begin{example}\label{ex:jumps}
Let $A>1$ and let $\varphi$ equal $1$ on $[1,A)$ and $A$ on $[A,\infty)$.
Separating the two intervals in \eqref{envelope} gives
\[
 \widetilde\varphi(p)=\min\{A,\max\{1,p/A\}\}.
\]
In particular, $\widetilde\varphi(A)=1$ while $\varphi(A)=A$.
One can also arrange arbitrarily large discrepancies for a single
growth function. Let $p_1=2$, $p_{j+1}=p_j^3$ and set $\varphi=1$
on $[1,2)$ and $\varphi(p)=p_j$ on $[p_j,p_{j+1})$.
Letting $r\uparrow p_j$ in \eqref{envelope} gives
\[
 \widetilde\varphi(p_j)\le p_{j-1},\qquad
 \frac{\varphi(p_j)}{\widetilde\varphi(p_j)}\ge p_{j-1}^2
 \quad(j\ge2).
\]
Thus \eqref{optimalmoment} can fail with $\varphi$ in place of
$\widetilde\varphi$. By Corollary~\ref{end} below this space lies
strictly between $L^\infty/\R$ and $\mathrm{BMO}$.
\end{example}

\subsection{A single symbol for all exponents}

The next construction places rescaled copies of the truncations from Lemma~\ref{cut} on disjoint
intervals. We first check how much the oscillation can increase on intervals that meet several
copies.

\begin{lemma}\label{assembly}
Let $1\le p<\infty$ and let $I_j$ be intervals whose concentric triples $3I_j$ are pairwise
disjoint. Suppose that each $u_j$ vanishes off $I_j$ and that for some $A_p\ge0$,
\[
 \omega_p(u_j)\le A_p\quad\text{and}\quad
 \left(\frac{1}{|I_j|}\int_{I_j}|u_j|^p\right)^{1/p}\le A_p,\qquad j\ge1 .
\]
Then $u=\sum_j u_j$ satisfies $\omega_p(u)\le 6A_p$.
\end{lemma}
\begin{proof}
If an interval $J$ meets at most one $I_j$ in positive measure, then $u$ agrees almost everywhere
on $J$ with zero or with a single $u_j$. Now suppose $J$ meets several intervals. Whenever $J$
meets both $I_j$ and $I_k$, disjointness of their triples leaves a gap of at least $|I_j|+|I_k|$
between them. It follows that $|I_j|\le |J|$ for each $I_j$ meeting $J$, and hence $I_j\subset3J$
up to endpoints. Summing over the disjoint intervals gives
\[
 \int_J |u|^p
 =\sum_{j:|J\cap I_j|>0}\int_{J\cap I_j}|u_j|^p
 \le A_p^p\sum_{j:|J\cap I_j|>0}|I_j|
 \le 3A_p^p|J|.
\]
Subtracting $u_J$ increases the normalized $L^p$ bound by at most a factor two. In particular, the
sum belongs to $L^p_{\mathrm{loc}}$ even near accumulation points of the intervals.
\end{proof}

\begin{proposition}\label{single}
For each growth function $\varphi$ there exists a nonnegative function $b$ supported in $[0,1]$
with $\|b\|_{\mathrm{BMO}^{(\varphi)}(\R)}\le1$ such that
\[
 c\widetilde{\varphi}(p)\le\omega_p(b)\le C\widetilde{\varphi}(p)
 \qquad(1\le p<\infty)
\]
for absolute constants $c,C>0$.
\end{proposition}
\begin{proof}
Let $x_j=2^{-j}$, $\rho_j=2^{-j-4}$ and $I_j=(x_j-\rho_j,x_j+\rho_j)$, $j\ge1$. The separation follows from
\[
 x_j-x_{j+1}=2^{-j-1}>3(\rho_j+\rho_{j+1}).
\]
For the one-dimensional functions of Lemma~\ref{cut}, set
\[
 u_j(x)=B_{2^j}\left(\frac{x-x_j}{\rho_j}\right)\quad\text{and}\quad
 b(x)=c_0\sum_{j=1}^\infty u_j(x).
\]
Translations and dilations preserve $\omega_p$. For the second hypothesis of Lemma~\ref{assembly},
set $r=2^j$. In logarithmic coordinates we have
\begin{align*}
 \left(\frac{1}{|I_j|}\int_{I_j}|u_j|^p\right)^{1/p}
 &=\frac{\widetilde{\varphi}(r)}r
   \left(\int_0^\infty\min(v,r)^p e^{-v}\,dv\right)^{1/p}\\
 &\le\frac{\widetilde{\varphi}(r)}r\min(\Gamma(p+1)^{1/p},r)
 \lesssim\frac{\widetilde{\varphi}(r)}r\min(p,r)
 \le\widetilde{\varphi}(p).
\end{align*}
Lemmas~\ref{cut} and \ref{assembly} allow us to fix an absolute constant $c_0>0$ small enough that
$\|b\|_{\mathrm{BMO}^{(\varphi)}}\le1$. The upper estimate now follows from \eqref{self}.

Given $p\ge1$, choose the smallest $j\ge1$ such that $r:=2^j\ge p$. This ensures $r\le2p$. Only
$u_j$ contributes on $I_j$, so the mean of $b$ there is
\[
 b_{I_j}=c_0\frac{\widetilde{\varphi}(r)}r
       \int_0^1\min\{\log(1/s),r\}\,ds
 =c_0\frac{\widetilde{\varphi}(r)}r(1-e^{-r})
 \le c_0\frac{\widetilde{\varphi}(r)}r.
\]
Moreover, $b=c_0\widetilde{\varphi}(r)$ on a subset of $I_j$ of relative measure $e^{-r}$. Therefore
\[
 \omega_p(b)\ge c_0\left(1-\frac1r\right)
       \widetilde{\varphi}(r)e^{-r/p}
 \ge \frac{c_0}{2}e^{-2}\widetilde{\varphi}(p),
\]
where we used $r\ge2$, $r/p\le2$, and the monotonicity of $\widetilde{\varphi}$.
\end{proof}

\begin{remark}
Integration in the remaining variables preserves the moments when $b$ is extended to $\R^n$ as
$b(x_1)$. For a fixed source space this single function tests its inclusion in every target
$\mathrm{BMO}^{(\varphi_2)}$. Indeed, by \eqref{self} and Proposition~\ref{single},
\[
 \|b\|_{\mathrm{BMO}^{(\varphi_2)}}
 \gtrsim_n\sup_{p\ge1}\frac{\widetilde{\varphi}(p)}
 {\widetilde{\varphi}_2(p)} .
\]
If the supremum is infinite, the same function belongs to the source space and lies outside the target.
\end{remark}

\Needspace{9\baselineskip}
\subsection{Distribution estimates and the power scale}
For a function $g$ on a probability space, all its moments can be
estimated in terms of its distribution function. We give the details
for general growth and then specialize to powers.

\begin{proposition}
Fix a growth function $\varphi$ and a measurable function $g$ on a probability space $(X,\mu)$. Let $A>0$.
If $(\int_X |g|^p\,d\mu)^{1/p}\le A\varphi(p)$ for all $p\ge1$, then
\[
 \mu\{|g|>Au\}\le\inf_{p\ge1}\left(\frac{\varphi(p)}{u}\right)^p,
 \qquad u>0.
\]
Conversely, this bound implies
$(\int_X |g|^p\,d\mu)^{1/p}\le 2^{1/p}A\varphi(2p)$ for $p\ge1$.
The two conditions are therefore equivalent up to constants if
$\varphi(2p)\lesssim\varphi(p)$.
\end{proposition}
\begin{proof}
Chebyshev's inequality holds at every exponent $p\ge1$, so
\[
 \mu\{|g|>Au\}\le\frac{1}{(Au)^p}\int_X|g|^p\,d\mu
 \le\left(\frac{\varphi(p)}{u}\right)^p.
\]
The infimum over $p$ is the tail bound. For the converse, split the layer-cake integral. Use the
estimate with exponent $2p$ above $\varphi(2p)$ and the trivial bound one below it. Thus
\[
 \int_X\frac{|g|^p}{A^p}\,d\mu
 =p\int_0^\infty v^{p-1}\mu\{|g|>Av\}\,dv
 \le\varphi(2p)^p
 +p\varphi(2p)^{2p}
       \int_{\varphi(2p)}^\infty v^{-p-1}\,dv
 =2\varphi(2p)^p.
\]
Taking $p$th roots gives the stated bound. In particular, if $\varphi(2p)\le D\varphi(p)$ for all
$p\ge1$, the tail bound recovers the moment estimate with $2DA$ in place of $A$.
\end{proof}

On a cube $Q$, suppose $(|Q|^{-1}\int_{Q}|g|^p)^{1/p}\le A\varphi(p)$ for all
$p\ge1$. For $p\ge2$, the Hardy--Littlewood maximal inequality gives
\[
 \left(\frac{1}{|Q|}\int_{Q}\sup_{x\in P\subseteq Q}
       \left(\frac{1}{|P|}\int_{P}|g(y)|\,dy\right)^p dx\right)^{1/p}
 \le |Q|^{-1/p}\|M(g\ind_Q)\|_p
 \le C_n\frac{p}{p-1}\left(\frac{1}{|Q|}\int_{Q} |g|^p\right)^{1/p}.
\]
Here the supremum runs over cubes $P$ containing $x$ and contained in
$Q$. For $1\le p<2$ the left side is bounded by its value at $2$.
Thus the local maximal function satisfies the same moment bounds
with $A$ replaced by $C_n\varphi(2)A$.

For other formulations of mean oscillation, see
\cite{LLO,FLLipschitz,FLZHausdorff}.

Let $(X,\mu)$ be a probability space.
For $\beta\ge0$, define
\[
 \|g\|_{\mathcal L^{\infty,\beta}(\mu)}
 =
 \sup_{p\ge1}p^{-\beta}\|g\|_{L^p(\mu)}.
\]
We write $\mathcal L^{\infty,\beta}(Q)$ when $d\mu=\ind_Q\,dx/|Q|$.

\begin{lemma}\label{lem:moments}
Suppose $(X,\mu)$ is a probability space and $g$ is measurable on $X$. If $\beta>0$, the following
conditions are equivalent. The constant $a>0$ may differ from one condition to the next.
\begin{enumerate}[label=\textup{(\roman*)}]
\item $\|g\|_{L^p(\mu)}\le a p^\beta$ for every $p\ge1$.
\item $\displaystyle\int_X\exp\left((|g|/a)^{1/\beta}\right)d\mu\le2$.
\item $\mu\{|g|>v\}\le2\exp\left(-(v/a)^{1/\beta}\right)$ for every $v>0$.
\end{enumerate}
The infima of the admissible constants $a>0$ are comparable with
constants depending only on $\beta$. If $\beta=0$, then
$\sup_{p\ge1}\|g\|_{L^p(\mu)}=\|g\|_{L^\infty(\mu)}$.
\end{lemma}
\begin{proof}
Normalize the constant in \textup{(i)} to one. By Markov's inequality,
\[
 \mu\{|g|>v\}\le v^{-p}\int_X|g|^p\,d\mu\le (p^\beta/v)^p,
 \qquad v>0,\quad p\ge1.
\]
When $v\ge e$, the choice $p=(v/e)^{1/\beta}$ reduces the right-hand side to $e^{-p}$.
For smaller $v$ use the bound one and enlarge the denominator in
the exponential. This proves \textup{(iii)} with a
constant depending only on $\beta$.

Starting instead from \textup{(iii)} with constant $a$, we use the layer-cake formula to obtain
\[
 \int_X|g|^p\,d\mu
 =
 p\int_0^\infty v^{p-1}\mu\{|g|>v\}\,dv
 \le
 2p\int_0^\infty v^{p-1}
       \exp\left(-(v/a)^{1/\beta}\right)dv
 =2a^p\Gamma(\beta p+1).
\]
The substitution $u=(v/a)^{1/\beta}$ and the identity $\Gamma(z+1)=z\Gamma(z)$ give the last equality. Stirling's formula reads
\[
 \Gamma(z+1)\sim\sqrt{2\pi z}\,(z/e)^z
 \qquad(z\to\infty).
\]
Setting $z=\beta p$ gives $\Gamma(\beta p+1)^{1/p}\le C_\beta p^\beta$ for large $p$. Continuity
covers the remaining compact interval. This proves \textup{(i)}.

To pass from \textup{(iii)} to \textup{(ii)}, fix $0<\eta<1$ and integrate the tail bound once more,
\[
 \int_X\exp\big(\eta(|g|/a)^{1/\beta}\big)\,d\mu
 =1+\eta\int_0^\infty e^{\eta v}\mu\{|g|>av^\beta\}\,dv
 \le 1+\frac{2\eta}{1-\eta}.
\]
At $\eta=1/3$ this is \textup{(ii)} with $3^\beta a$ in place of $a$.
Conversely, by \textup{(ii)} and Markov's inequality,
\[
 \mu\{|g|>v\}
 \le e^{-(v/a)^{1/\beta}}\int_X \exp\big((|g|/a)^{1/\beta}\big)\,d\mu
 \le2e^{-(v/a)^{1/\beta}} .
\]
The constant in \textup{(ii)} thus works in \textup{(iii)} without change.
By homogeneity, the three optimal constants are comparable up to factors
depending only on $\beta$. For $\beta=0$, use the monotonicity of the
$L^p$ norms on a measure space of total mass one and their limit as $p\to\infty$.
\end{proof}

\begin{proposition}\label{prop:growth-jn}
Let $0<\beta\le1$. A locally integrable function $b$ belongs to
$\mathrm{BMO}^{(\beta)}$ if and only if there is an $a>0$ such that for every
cube $Q$ and every $v>0$,
\[
 \frac{|\{x\in Q:|b(x)-b_Q|>v\}|}{|Q|}
 \le 2\exp\left[-\left(\frac{v}{a}\right)^{1/\beta}\right].
\]
The infimum of the admissible $a$ is comparable to
$\|b\|_{\mathrm{BMO}^{(\beta)}}$, with constants depending only on $\beta$.
\end{proposition}
\begin{proof}
Apply Lemma~\ref{lem:moments} to $g=b-b_Q$ and the probability
measure $\frac{dx}{|Q|}$ on $Q$, then take the supremum over $Q$.
\end{proof}

At $\beta=1$, the tail has the classical John--Nirenberg form.
For $0<\beta<1$, the power $1/\beta$ comes from the full
$L^p$ growth condition in \eqref{growth}. At $\beta=0$
the corresponding local condition is an essential supremum bound.

When $0<\beta\le1$, the infimum of the admissible $a$ in
condition~\textup{(ii)} of Lemma~\ref{lem:moments} is the Luxemburg norm for the Young
function $e^{v^{1/\beta}}-1$. For $\beta>1$ one can modify this
function near zero to obtain a Young function and an equivalent
norm.

\begin{proposition}\label{prop:banach}
The space $\mathcal L^{\infty,\beta}(\mu)$ is a Banach function
space. For every growth function $\varphi$, the space $\mathrm{BMO}^{(\varphi)}$ modulo constants is a Banach
space. If $0\le\beta_1\le\beta_2$, then
\[
 \|g\|_{\mathcal L^{\infty,\beta_2}(\mu)}
 \le\|g\|_{\mathcal L^{\infty,\beta_1}(\mu)}
 \quad\text{and}\quad
 \|u\|_{\mathrm{BMO}^{(\beta_2)}}\le\|u\|_{\mathrm{BMO}^{(\beta_1)}}.
\]
\end{proposition}
\begin{proof}
The Fatou property follows by monotone convergence at each exponent and interchange of suprema.
Indicators have norm at most one, and $\int_E |g|\,d\mu\le\|g\|_1$ is controlled by the growth
norm. The lattice property and triangle inequality for the growth norm
follow from the corresponding properties of every $L^p$ norm.
The term $p=1$ separates functions modulo equality almost everywhere.
If $(g_j)$ is Cauchy for this norm, it converges in $L^1(\mu)$
to a function $g$, and some subsequence $(g_{k_i})$ converges to $g$ almost everywhere.
Fatou's lemma along this subsequence implies, for fixed $j$ and $p\ge1$,
\[
 p^{-\beta}\|g_j-g\|_{L^p(\mu)}
 \le\liminf_{i\to\infty}
       \|g_j-g_{k_i}\|_{\mathcal L^{\infty,\beta}(\mu)}.
\]
The right-hand side tends to zero as $j\to\infty$ by the Cauchy property, independently of $p$.
Taking the supremum over $p$ proves norm convergence.

For an arbitrary growth function $\varphi$, let $(u_j)$ be Cauchy in
$\mathrm{BMO}^{(\varphi)}$. Fix a cube $Q_0$ and choose representatives
with $(u_j)_{Q_0}=0$. If $v=u_j-u_k$ and $R\supset Q_0$, then
\[
 |v_R|\le\frac{1}{|Q_0|}\int_{Q_0}|v-v_R|\le\frac{|R|}{|Q_0|}\omega_1(v),\qquad
 \frac{1}{|R|}\int_{R} |v|\le\left(1+\frac{|R|}{|Q_0|}\right)\omega_1(v).
\]
As $\omega_1(v)\le\|v\|_{\mathrm{BMO}^{(\varphi)}}$, the sequence
converges locally in $L^1$ to some $u$ with $u_{Q_0}=0$. Choose a
subsequence $u_{k_i}$ converging almost everywhere. The averages converge
on every cube. Thus, by Fatou's lemma,
\[
 \frac1{\varphi(p)}\left(\frac{1}{|Q|}\int_{Q}|u_j-u-(u_j-u)_Q|^p\right)^{1/p}
 \le\liminf_{i\to\infty}\|u_j-u_{k_i}\|_{\mathrm{BMO}^{(\varphi)}} .
\]
This bound holds uniformly in $p,Q$ and tends to zero as $j\to\infty$. Hence the convergence holds in the growth norm.
A function with zero norm is constant almost everywhere, by the
case $p=1$. The monotonicity statements follow from
$p^{-\beta_2}\le p^{-\beta_1}$.
\end{proof}

P\'erez and Trujillo-Gonz\'alez \cite{PT} used exponential oscillation
classes in weighted commutator estimates. For their
role in two-weight bump conditions, see Cruz-Uribe, Moen and Tran
\cite{CMT}. For $r\ge1$ the class $\mathrm{Osc}(\exp L^r)$ consists of
locally integrable functions modulo constants for which
\[
 \|b\|_{\mathrm{Osc}(\exp L^r)}
 :=\sup_Q\inf\left\{\lambda>0:\frac{1}{|Q|}\int_{Q}
 \exp\left(\frac{|b-b_Q|^r}{\lambda^r}\right)\le2\right\}<\infty .
\]
\begin{proposition}\label{prop:endpoints}
One has, with equivalence of norms,
\[
 \mathrm{BMO}^{(0)}=L^\infty/\R\quad\text{and}\quad
 \mathrm{BMO}^{(\beta)}=\mathrm{BMO}\quad\text{for }\beta\ge1.
\]
For $0<\beta\le1$,
\[
 \mathrm{BMO}^{(\beta)}=\mathrm{Osc}(\exp L^{1/\beta}).
\]
For every $0\le\beta_1<\beta_2\le1$ the inclusion
$\mathrm{BMO}^{(\beta_1)}\subset\mathrm{BMO}^{(\beta_2)}$ is strict.
\end{proposition}
\begin{proof}
The inequality
$\|u\|_{\mathrm{BMO}^{(0)}}\le2\inf_{c\in\R}\|u-c\|_\infty$
is immediate. Conversely, on each cube the essential range of
$u$ has diameter at most $2\|u\|_{\mathrm{BMO}^{(0)}}$. An increasing
sequence of cubes exhausting $\R^n$ shows that the same bound holds for the
global essential range. Its midpoint is a constant $c$ for which
$\|u-c\|_\infty\le\|u\|_{\mathrm{BMO}^{(0)}}$.

The John--Nirenberg theorem \cite{JohnNirenberg} implies
\[
 \left(\frac{1}{|Q|}\int_{Q}|u-u_Q|^p\,dx\right)^{1/p}
 \le C_n p\|u\|_{\mathrm{BMO}},\qquad p\ge1.
\]
It follows that $\|u\|_{\mathrm{BMO}^{(\beta)}}\le C_n\|u\|_{\mathrm{BMO}}$ whenever $\beta\ge1$.
The choice $p=1$ gives the reverse bound. On each cube, Lemma~\ref{lem:moments} identifies the
exponential oscillation norm with constants independent of $Q$.

The strict inclusions follow from Example~\ref{ex:strict}.
\end{proof}

\begin{remark}\label{rem:collapse}
The uncentered expression always gives the $L^\infty$ norm. Indeed,
\[
 \sup_Q\|u\|_{\mathcal L^{\infty,\beta}(Q)}=\|u\|_\infty.
\]
Each normalized $L^p$ norm is at most $\|u\|_\infty$. For the reverse inequality, take $p=1$ and
apply the Lebesgue differentiation theorem. A
fixed-cube exponential norm alone does not control oscillations
uniformly on its subcubes. For example, on $Q=(0,1)$ set
$u_N=N\ind_{(0,e^{-N})}$, $N\ge1$. Then $\int_Q e^{|u_N|}=2-e^{-N}$,
but on $(0,2e^{-N})$ the mean oscillation is $N/2$.
\end{remark}

\begin{corollary}\label{end}
The spaces $\mathrm{BMO}^{(\varphi_1)}$ and $\mathrm{BMO}^{(\varphi_2)}$
coincide if and only if $\widetilde\varphi_1\simeq\widetilde\varphi_2$.
In particular,
\begin{align*}
 \mathrm{BMO}^{(\varphi)}=\mathrm{BMO}
 &\quad\Longleftrightarrow\quad \inf_{p\ge1}\varphi(p)/p>0,\\
 \mathrm{BMO}^{(\varphi)}=L^\infty/\R
 &\quad\Longleftrightarrow\quad \sup_{p\ge1}\varphi(p)<\infty.
\end{align*}
\end{corollary}
\begin{proof}
After normalization by $b_{Q_0}=0$ on a fixed cube, convergence in
either space implies convergence in $L^1_{\mathrm{loc}}$, as shown
in Proposition~\ref{prop:banach}. If the spaces coincide, the closed
graph theorem therefore gives equivalence of their norms.

Now apply \eqref{embednorm} in both directions, using
Proposition~\ref{prop:endpoints} for the growth functions $p$ and $1$. For the first endpoint, \eqref{envelope} gives
\[
 \inf_{p\ge1}\frac{\widetilde{\varphi}(p)}p
 =\inf_{p\ge1}\inf_{1\le u\le p}\frac{\varphi(u)}u
 =\inf_{u\ge1}\frac{\varphi(u)}u .
\]
For the other endpoint, $\widetilde{\varphi}\le\varphi$ gives one direction. Conversely, suppose
that $\varphi$ is unbounded. Fix $A>1$ and take $r$ with $\varphi(r)\ge A$. For $p\ge Ar$ split
the infimum in \eqref{envelope} at $r$. The terms with $u\le r$ are at least $p/r$, and the others
are at least $A$. Thus $\widetilde{\varphi}$ is unbounded too.
\end{proof}

For the growth function $\varphi(p)=1+\log p$ the quotient
$\varphi(p)/p$ decreases. Thus \eqref{embednorm} gives, for $0<\beta\le1$,
\[
 L^\infty/\R\subsetneq\mathrm{BMO}^{(\varphi)}
             \subsetneq\mathrm{BMO}^{(\beta)} .
\]

\Needspace{11\baselineskip}
\section{Atomic decomposition and duality}\label{sec:duality}

\subsection{The dual of the atomic Hardy space}

The normalization in \eqref{ma} depends on the exponent $p$ through
$\varphi(p)$. For weighted Hardy
spaces see \cite{GarciaCuerva,MuckenhouptWheeden}, and for duality in
the Musielak--Orlicz setting see \cite{JiaChang,LiangYang}.
The cancellation condition in \eqref{ma} applies also to large cubes.
For local Hardy spaces, see \cite{Goldberg,YangYangLocal}.
\begin{proof}[Proof of Theorem~\ref{general}]
Let $\mathcal A$ be the collection of atoms in \eqref{ma}. The map
\[
 S:\ell^1(\mathcal A)\longrightarrow L^1_0\quad\text{and}\quad
 S\lambda=\sum_{a\in\mathcal A}\lambda_a a
\]
is well defined. Indeed, each $\lambda\in\ell^1(\mathcal A)$ has at most countably many nonzero coordinates, and
\[
 \sum_{a\in\mathcal A}\|\lambda_a a\|_1
 \le\sum_{a\in\mathcal A}|\lambda_a|
 =\|\lambda\|_{\ell^1(\mathcal A)}.
\]
The series converges absolutely in $L^1$ to a function of integral zero. The bound above also
shows that $\ker S$ is closed. Combining coefficients of identical atoms never increases the sum
of their absolute values. Hence
\[
 \|f\|_{H^{(\varphi)}}
 =\inf_{S\lambda=f}\|\lambda\|_{\ell^1(\mathcal A)}
 =\|\lambda+\ker S\|_{\ell^1(\mathcal A)/\ker S},
 \qquad S\lambda=f .
\]
We obtain an isometric identification of $H^{(\varphi)}$ with a Banach quotient. The tails satisfy
\[
 \left\|f-\sum_{j=1}^N\lambda_j a_j\right\|_{H^{(\varphi)}}
 \le\sum_{j>N}|\lambda_j|\longrightarrow0 .
\]

Density of $\mathcal D_0$ now reduces to approximating a single atom. An atom with $p=1$ is
already bounded. In the remaining case $p'<\infty$, set $T_N(u)=\max(-N,\min(u,N))$ and
\[
 a_N=\left[T_N(a)-\frac{1}{|Q|}\int_{Q} T_N(a)\right]\ind_Q .
\]
The cancellation $\int_Q a=0$ allows us to subtract $a$ inside the average. By H\"older's inequality,
\[
 \|a-a_N\|_{p'}
 \le\|a-T_N(a)\|_{p'}+
 |Q|^{1/p'}\left|\frac{1}{|Q|}\int_{Q} (T_N(a)-a)\right|
 \le2\|a-T_N(a)\|_{p'}\longrightarrow0 .
\]
The difference is supported in $Q$ and still has mean zero. It follows from \eqref{ma} that
\[
 \|a-a_N\|_{H^{(\varphi)}}
 \le\varphi(p)|Q|^{1/p}\|a-a_N\|_{p'}\longrightarrow0.
\]
This proves density.

Fix $b\in\mathrm{BMO}^{(\varphi)}$. Cancellation gives the estimate
\[
 \left|\int ab\right|\le \|a\|_{p'}\|b-b_Q\|_{L^p(Q)}
 \le\|b\|_{\mathrm{BMO}^{(\varphi)}}.
\]
We must show that this pairing vanishes on $\ker S$. Suppose $S\lambda=0$ and set $b_N=\max(-N,\min(b,N))$. By \eqref{eq:center},
\[
 \|b_N\|_{\mathrm{BMO}^{(\varphi)}}\le2\|b\|_{\mathrm{BMO}^{(\varphi)}}
 \quad\text{and}\quad \sum_a\lambda_a\int ab_N=\int b_N S\lambda=0.
\]
On the support of $a$ we have $|ab_N|\le |ab|\in L^1$. In addition,
\[
 \left|\lambda_a\int ab_N\right|
 \le2|\lambda_a|\|b\|_{\mathrm{BMO}^{(\varphi)}}\quad\text{and}\quad
 \sum_a 2|\lambda_a|\|b\|_{\mathrm{BMO}^{(\varphi)}}<\infty .
\]
Dominated convergence applies twice, first on $Q$ and then for counting measure on $\mathcal A$. We obtain
\[
 \sum_a\lambda_a\int ab
 =\lim_{N\to\infty}\sum_a\lambda_a\int ab_N=0 .
\]
Thus $\Lambda_b(f)=\sum_a\lambda_a\int ab$ is independent of the representation $S\lambda=f$. For
$f\in\mathcal D_0$ a single multiple of a bounded atom represents $f$, so this definition agrees
with $\int fb$. In general,
\[
 |\Lambda_b(f)|\le\|b\|_{\mathrm{BMO}^{(\varphi)}}\|\lambda\|_{\ell^1(\mathcal A)}.
\]
Taking the infimum over $\lambda$ gives the upper bound for $\|\Lambda_b\|$.

For the converse, fix $\Lambda\in(H^{(\varphi)})^*$. Extending a mean-zero function $h\in L^{p'}(Q)$ by zero gives
\begin{equation}\label{testbound}
 |\Lambda(h)|\le \|\Lambda\|\,\varphi(p)|Q|^{1/p}\|h\|_{L^{p'}(Q)} .
\end{equation}
Taking $p=2$, we obtain a bounded functional on the closed subspace
\[
 L^2_0(Q)=\{h\in L^2(Q):\textstyle\int_Qh=0\}.
\]
By the Riesz representation theorem there exists $u^{(Q)}\in L^2_0(Q)$ such that
$\Lambda(h)=\int_Q hu^{(Q)}$ on this subspace. Let $Q_j=[-2^j,2^j]^n$, $j\ge1$. If $h\in
L^2_0(Q_j)$, its extension by zero belongs to $L^2_0(Q_{j+1})$, and therefore
\[
 \int_{Q_j} h\,(u^{(Q_{j+1})}-u^{(Q_j)})=0 .
\]
Only constants are orthogonal to $L^2_0(Q_j)$. We may therefore choose $c_j$ recursively, starting with $c_1=0$, so that
\[
 u^{(Q_{j+1})}+c_{j+1}=u^{(Q_j)}+c_j\quad\text{a.e. on }Q_j .
\]
These representatives define a single $b\in L^2_{\mathrm{loc}}$. Every $h\in\mathcal D_0$ is supported in some $Q_j$ and hence
\[
 \Lambda(h)=\int_{Q_j}hu^{(Q_j)}=\int_{\R^n} hb .
\]

Now apply \eqref{testbound} to $(g-g_Q)\ind_Q$ with an arbitrary bounded function $g$ on $Q$. We obtain
\[
 \left|\int_Q(b-b_Q)g\right|
 =|\Lambda((g-g_Q)\ind_Q)|
 \le2\|\Lambda\|\varphi(p)|Q|^{1/p}\|g\|_{L^{p'}(Q)} .
\]
For $1<p<\infty$ take
$g=\operatorname{sgn}(b-b_Q)\min\{|b-b_Q|,N\}^{p-1}$.
Dividing by $|Q|$ and computing the norm of $g$, we find
\[
 \frac{1}{|Q|}\int_{Q}\min\{|b-b_Q|,N\}^p
 \le \frac{1}{|Q|}\int_{Q} (b-b_Q)g
 \le 2\|\Lambda\|\varphi(p)
 \left(\frac{1}{|Q|}\int_{Q}\min\{|b-b_Q|,N\}^p\right)^{1/p'}.
\]
If the average on the left is positive, divide by its $1/p'$ power.
If the average vanishes, the same estimate is immediate.
Monotone convergence now yields
\[
 \left(\frac{1}{|Q|}\int_{Q}|b-b_Q|^p\right)^{1/p}\le2\varphi(p)\|\Lambda\|.
\]
At $p=1$ the test function is simply $g=\operatorname{sgn}(b-b_Q)$ on $Q$. Taking suprema over $Q$
and $p$ gives $\|b\|_{\mathrm{BMO}^{(\varphi)}}\le2\|\Lambda\|$. By density, $\Lambda_b=\Lambda$
on $\mathcal D_0$ implies equality on $H^{(\varphi)}$. Uniqueness modulo constants follows
locally. Indeed, the difference of two representatives is constant on each $Q_j$ and these
constants agree on overlaps.

Let $B$ denote the embedding norm in \eqref{embednorm}. If $B<\infty$, then for $f\in\mathcal D_0$
the preceding dual norm comparison implies
\[
 \|f\|_{H^{(\varphi_1)}}
 \le 2\sup_{\|b\|_{\mathrm{BMO}^{(\varphi_1)}}\le1}\left|\int fb\right|
 \le 2B\sup_{\|b\|_{\mathrm{BMO}^{(\varphi_2)}}\le1}\left|\int fb\right|
 \le 2B\|f\|_{H^{(\varphi_2)}}.
\]
By density this extends to $H^{(\varphi_2)}$. The extension is the identity because both spaces
embed continuously in $L^1$. Conversely the adjoint of a bounded inclusion on the Hardy side is
the inclusion on the oscillation side, as is seen by testing on
$\mathcal D_0$. More precisely, if $A$ is the norm of the Hardy space
inclusion, then
\[
 \|b\|_{\mathrm{BMO}^{(\varphi_2)}}
 \le 2\|\Lambda_b\|_{(H^{(\varphi_2)})^*}
 \le 2A\|\Lambda_b\|_{(H^{(\varphi_1)})^*}
 \le 2A\|b\|_{\mathrm{BMO}^{(\varphi_1)}} .
\]
Thus $A\le 2B$ and $B\le 2A$. In view of \eqref{embednorm},
\begin{equation}\label{eq:Hembednorm}
 \|\mathrm{Id}:H^{(\varphi_2)}\to H^{(\varphi_1)}\|
 \simeq_n\sup_{p\ge1}
          \frac{\widetilde{\varphi}_1(p)}{\widetilde{\varphi}_2(p)} .
\end{equation}
Finally, a set inclusion between these Hardy spaces is continuous by
the closed graph theorem, since both spaces embed continuously in
$L^1$. The asserted inclusions now follow from Theorem~\ref{embed}.
\end{proof}

\begin{corollary}\label{cor:hardy-end}
Let $\varphi_1$ and $\varphi_2$ be growth functions. Then $H^{(\varphi_1)}$ and $H^{(\varphi_2)}$
coincide if and only if $\widetilde{\varphi}_1\simeq\widetilde{\varphi}_2$. In particular, if
$\varphi$ is a growth function, then
\[
 H^{(\varphi)}=H^1\iff \inf_{p\ge1}\varphi(p)/p>0\quad\text{and}\quad
 H^{(\varphi)}=L^1_0\iff \sup_{p\ge1}\varphi(p)<\infty .
\]
\end{corollary}
\begin{proof}
If the spaces coincide as sets, their norms are equivalent by the closed graph theorem, as both
embed continuously in $L^1$. Applying the embedding criterion in Theorem~\ref{general} in both
directions proves the first assertion. At the endpoints the norms on $\mathcal D_0$ are equivalent
by Corollary~\ref{end} and classical duality. Bounded atomic decompositions imply density of
$\mathcal D_0$ in $H^1$. To approximate an element of $L^1_0$, truncate it in space and height,
then subtract the integral of the truncation times a fixed function in $L^\infty$ of compact
support and integral one. This correction tends to zero in $L^1$, so the corresponding completions
of $\mathcal D_0$ agree in $L^1$.
\end{proof}

\subsection{Orlicz atoms on a fixed cube}\label{sec:orlicz}

Let $\Theta(v)=\sup_{u\ge0}(uv-\Phi(u))$ denote the complementary
function of $\Phi$. We allow $\Theta$ to take the value $+\infty$.
For earlier results on Orlicz norms and atomic preduals, see
Str\"omberg \cite{Stromberg} and Viviani \cite{Viviani}.
On a probability space, the associate and Luxemburg norms satisfy
\cite{BennettSharpley,RaoRen}
\[
 \|g\|_\Theta\le\sup_{\int\Phi(|f|)\le1}\int|fg|\le2\|g\|_\Theta.
\]
Young's inequality proves the upper bound. To prove the lower
bound, take $\lambda$ greater than the displayed supremum. For each
bounded $u\ge0$, convexity makes $u/\max\{1,\int\Phi(u)\}$ admissible,
so
\[
 \int\left(\frac{u|g|}{\lambda}-\Phi(u)\right)
 \le\max\left\{1,\int\Phi(u)\right\}-\int\Phi(u)\le1.
\]
Enumerate the nonnegative rationals starting with zero. At each point
choose $u$ to be the first maximizer of $r|g|/\lambda-\Phi(r)$ among
the first $k$ rationals. The resulting measurable integrands increase
to $\Theta(|g|/\lambda)$ by continuity of $\Phi$. Hence $\int\Theta(|g|/\lambda)\le1$ by monotone convergence.

\begin{proposition}\label{localor}
Fix a growth function $\varphi$ and a finite Young function $\Phi$ satisfying $\Phi(u)\ge u$.
Write $\Theta$ for its complementary function. Assume $\Phi(2u)\lesssim\Phi(u)$ for large $u$ and
that, uniformly over all cubes,
\[
 \|g\|_{\Theta,Q}\simeq
 \sup_{p\ge1}\frac{1}{\varphi(p)}\left(\frac{1}{|Q|}\int_{Q}|g|^p\right)^{1/p}.
\]
Then $H[\Phi]=H^{(\varphi)}$ with equivalent norms. Each $\Phi$-atom on $Q$ is a sum of moment
atoms on $Q$ with uniformly summable coefficients.
\end{proposition}
\begin{proof}
Fix $Q$ and let $X_Q$ consist of the sums $h=\sum_j\lambda_j a_j$
with $\sum_j|\lambda_j|<\infty$, where every $a_j$ has mean zero,
is supported in $Q$ and satisfies
\[
 \left(\int_Q|a_j|^{p_j'}\right)^{1/p_j'}
 \le\frac{|Q|^{-1/p_j}}{\varphi(p_j)}
 \qquad(1\le p_j<\infty),
\]
with the essential supremum on the left for $p_j=1$.
All size bounds use $Q$ itself, even for atoms supported in a smaller
cube. We norm $X_Q$ by the infimum of $\sum_j|\lambda_j|$ over all such representations. As in Theorem~\ref{general}, atomic
summation is contractive into $L^1_0(Q)$, so its kernel is closed
and the quotient is complete.
Arguing as in the proof of Theorem~\ref{general}, now with the fixed cube $Q$, we identify $X_Q^*$
with the space of functions $g$ modulo constants of finite local oscillation. The norm of the
functional represented by $g$ is equivalent to
\[
 \sup_{p\ge1}\frac1{\varphi(p)}
       \left(\frac{1}{|Q|}\int_{Q}|g-g_Q|^p\right)^{1/p}.
\]
Indeed, restriction to $L^2_0(Q)$ is continuous with bound
$\varphi(2)|Q|^{1/2}$ times the functional norm. Its representing
function $g$ is unique modulo constants because the orthogonal complement of $L^2_0(Q)$ in
$L^2(Q)$ consists of constants. The restriction determines the functional on $X_Q$ by density of
the bounded mean-zero functions. Testing with centered bounded functions as in
\eqref{testbound} controls the displayed supremum by twice the
functional norm. Conversely, truncating $g$ and passing to the limit
in each absolutely summable representation, as in Theorem~\ref{general},
shows that this supremum bounds the functional norm. By the Orlicz--H\"older inequality,
\[
 \frac{1}{|Q|}\int_{Q} |hk|\le2\|h\|_{\Phi,Q}\|k\|_{\Theta,Q}.
\]
To see this, use $uv\le\Phi(u)+\Theta(v)$ with each function divided by a number larger than its
Luxemburg norm. Integrate and let the two numbers decrease to the respective norms. If $h$ is
bounded and has mean zero, then $\int_Q hg=\int_Q h(g-g_Q)$. Duality and the assumed local norm
comparison give
\[
 \|h\|_{X_Q}
 \simeq\sup_{\|g-g_Q\|_{\Theta,Q}\le1}
                    \left|\int_Qhg\right|
 \simeq |Q|\|h\|_{\Phi,Q}.
\]
For clarity we verify the lower bound in the second comparison. At every admissible scale $\lambda>0$, Jensen's inequality gives
\[
 \Theta(|g_Q|/\lambda)\le\frac{1}{|Q|}\int_{Q}\Theta(|g|/\lambda)\le1 .
\]
It follows that $\|g_Q\|_{\Theta,Q}\le\|g\|_{\Theta,Q}$ and
$\|g-g_Q\|_{\Theta,Q}\le2\|g\|_{\Theta,Q}$. We shall use these bounds to show that
\[
 |Q|\|h\|_{\Phi,Q}
 \le\sup_{\|g\|_{\Theta,Q}\le1}\left|\int_Q hg\right|
 \le2\sup_{\|g-g_Q\|_{\Theta,Q}\le1}\left|\int_Q hg\right|.
\]
The second inequality follows from $\|g-g_Q\|_{\Theta,Q}\le2\|g\|_{\Theta,Q}$. For the first,
assume $h\ne0$ and fix $0<\lambda<\|h\|_{\Phi,Q}$. Set $v=|h|/\lambda$ and $w=\Phi'_+(v)$. As
$\Phi$ is finite and $h$ is bounded, $w$ is bounded. The supporting line to $\Phi$ at $v$ has
slope $w$, so $\Theta(w)=vw-\Phi(v)$ even when $\Theta$ is infinite elsewhere. With
$D=\max\{1,|Q|^{-1}\int_{Q}\Theta(w)\}$, the function $g=w\operatorname{sgn}(h)/D$ on $\{h\ne0\}$ and $g=0$
on $\{h=0\}$ satisfies $|Q|^{-1}\int_{Q}\Theta(|g|)\le1$ by convexity. Thus
\[
 \frac{1}{|Q|}\int_{Q} hg=\frac{\lambda}{D}\left(\frac{1}{|Q|}\int_{Q}\Phi(v)+\frac{1}{|Q|}\int_{Q}\Theta(w)\right)>\lambda,
\]
where the strict inequality follows from $|Q|^{-1}\int_{Q}\Phi(v)>1$. Letting $\lambda\uparrow\|h\|_{\Phi,Q}$ proves the claim.

Bounded mean-zero functions are dense in $X_Q$ by truncation and
subtraction of the average. On the Orlicz side, the doubling
hypothesis implies that $\Phi(c|h|)$ is integrable for every fixed
$c>0$ whenever $h\in L^\Phi(Q)$. Dominated convergence at each
fixed scale gives $\|h-T_N(h)\|_{\Phi,Q}\to0$. If $h_Q=0$, Jensen's inequality gives
\[
 \|T_N(h)-(T_N(h))_Q-h\|_{\Phi,Q}\le 2\|T_N(h)-h\|_{\Phi,Q}.
\] Both completions embed continuously into $L^1(Q)$,
so the norm comparison extends to every mean-zero
$h\in L^\Phi(Q)$. By the definition of $X_Q$, each such $h$ has a
representation by moment atoms supported on $Q$, with coefficient
sum at most twice the quotient norm. Conversely, the same norm
comparison shows that every moment atom has uniformly bounded
$|Q|\|\cdot\|_{\Phi,Q}$. Summing the local decompositions proves
both global inclusions.
\end{proof}

We now apply Proposition~\ref{localor} with the envelope
$\widetilde\varphi$. The use of the envelope is important here,
since the estimate in Lemma~\ref{regular} involves all subcubes of $Q$.
For a measurable function $g$ on $(X,\mu)$ write
\[
 g^*(s)=\inf\{\lambda\ge0:\mu(\{|g|>\lambda\})\le s\},\qquad s>0.
\]

\begin{theorem}\label{canonicalatoms}
Let $\varphi$ be a growth function and define $\Phi_\varphi$ by \eqref{canonical}. Then
$\Phi_\varphi$ is a Young function and, for every $u\ge0$,
\[
 \Phi_\varphi(u)\simeq u\widetilde{\varphi}(\log(e+u))\quad\text{and}\quad
 \Phi_\varphi(2u)\le4\Phi_\varphi(u).
\]
Moreover, with equivalence of norms up to dimensional constants,
\[
 H^{(\varphi)}=H^{(\widetilde{\varphi})}=H[\Phi_\varphi].
\]
If $a$ is a $\Phi_\varphi$-atom on a cube $Q$, then $a$ admits a decomposition into
$\widetilde{\varphi}$-moment atoms on $Q$ with a uniformly bounded sum of absolute values of the
coefficients.
\end{theorem}
\begin{proof}
The function
$u\mapsto\widetilde{\varphi}(\log(e+u))$ is nondecreasing. Hence its integral
$\Phi_\varphi$ is convex, vanishes at the origin, and satisfies
$\Phi_\varphi(u)\ge u$ because $\widetilde{\varphi}\ge1$. For $u\ge0$,
\[
 \log(e+2u)\le2\log(e+u)\quad\text{and}\quad
 \widetilde{\varphi}(\log(e+2u))\le2\widetilde{\varphi}(\log(e+u)),
\]
where the second inequality follows from the monotonicity of
$\widetilde{\varphi}(p)/p$. Restricting the integral in \eqref{canonical} to $[u/2,u]$ for the
lower bound and replacing the integrand by its value at $u$ for the upper bound, we obtain
\begin{equation}\label{phiestimate}
 \tfrac14 u\widetilde{\varphi}(\log(e+u))\le\Phi_\varphi(u)
 \le u\widetilde{\varphi}(\log(e+u)).
\end{equation}
Substituting $s=2v$ in the defining integral gives the doubling estimate
\[
 \Phi_\varphi(2u)
 =2\int_0^u\widetilde{\varphi}(\log(e+2v))\,dv
 \le4\int_0^u\widetilde{\varphi}(\log(e+v))\,dv
 =4\Phi_\varphi(u).
\]

Fix a cube $Q$ and equip it with the probability measure $d\mu=dx/|Q|$. To compare the local norms, consider the associate norm
\[
 \|g\|_*=\sup\left\{\int_Q|gh|\,d\mu:
 \int_Q\Phi_\varphi(|h|)\,d\mu\le1\right\}.
\]
Let $g$ satisfy $\|g\|_{L^p(\mu)}\le\widetilde{\varphi}(p)$ for every
$p\ge1$. For $0<s<1$ and $g\ne0$, Chebyshev's inequality takes the form
\[
 \mu\{|g|>s^{-1/p}\|g\|_{L^p(\mu)}\}
 \le\frac{\|g\|_{L^p(\mu)}^p}{(s^{-1/p}\|g\|_{L^p(\mu)})^p}=s .
\]
With $p=\log(e/s)$ the definition of $g^*$ implies
\[
 g^*(s)\le s^{-1/p}\|g\|_{L^p(\mu)}
 \le e\widetilde{\varphi}(\log(e/s)),
\]
where $s^{-1/p}=\exp(\log(1/s)/(1+\log(1/s)))\le e$.
Fix an admissible $h$ in the definition of the associate norm. Split $(0,1)$ into the sets where
$h^*(s)\le s^{-1/2}$ and $h^*(s)>s^{-1/2}$. On the first set, $\widetilde{\varphi}(p)\le p$ gives
\[
 \int_{\{h^*\le s^{-1/2}\}}g^*(s)h^*(s)\,ds
 \le e\int_0^1 s^{-1/2}\log(e/s)\,ds<\infty .
\]
On the second set $\log(e/s)\le3\log(e+h^*(s))$. By the inequality
$\widetilde{\varphi}(3p)\le3\widetilde{\varphi}(p)$ and \eqref{phiestimate},
\[
 \int_{\{h^*> s^{-1/2}\}}g^*(s)h^*(s)\,ds
 \le3e\int_0^1 h^*(s)\widetilde{\varphi}(\log(e+h^*(s)))\,ds
 \le12e\int_Q\Phi_\varphi(|h|)\,d\mu\le12e .
\]
The Hardy--Littlewood rearrangement inequality now implies
\[
 \int_Q|gh|\,d\mu\le\int_0^1g^*(s)h^*(s)\,ds\lesssim1 .
\]
This bound holds for every admissible $h$, so $\|g\|_*\lesssim1$.

Conversely, assume $\|g\|_*\le1$. Fix $0<s<1$ and a measurable
set $E$ with $\mu(E)=s$. Set
\[
 h=\frac{\ind_E}{s\widetilde{\varphi}(\log(e+1/s))}.
\]
Because $0\le h\le1/s$, the upper bound in \eqref{phiestimate} implies
\[
 \int_Q\Phi_\varphi(h)\,d\mu
 \le\widetilde{\varphi}(\log(e+1/s))\int_E h\,d\mu=1.
\]
Thus $h$ is admissible. For $0\le v<g^*(s)$ the set $\{|g|>v\}$ has measure greater than $s$ and
contains a subset of measure $s$, as $\mu$ is nonatomic. Taking the supremum over these sets and
then letting $v\uparrow g^*(s)$ gives the first inequality below, which is trivial if $g^*(s)=0$.
Testing with $h$ gives the second.
\[
 g^*(s)\le\sup_{\mu(E)=s}\frac1s\int_E|g|\,d\mu
 \le\widetilde{\varphi}(\log(e+1/s))\le2\widetilde{\varphi}(\log(e/s)).
\]
Monotonicity of $\widetilde{\varphi}$ and the decrease of $\widetilde{\varphi}(p)/p$ imply, for $p\ge1$,
\[
 \widetilde{\varphi}(1+u)\le\widetilde{\varphi}(p)\max(1,(1+u)/p).
\]
The change of variables $s=e^{-u}$ now yields
\[
 \|g\|_{L^p(\mu)}
 \le2\left(\int_0^\infty\widetilde{\varphi}(1+u)^p e^{-u}\,du\right)^{1/p}
 \le2\widetilde{\varphi}(p)\left(1+\frac{1+\Gamma(p+1)^{1/p}}p\right)
 \lesssim\widetilde{\varphi}(p).
\]
Let $\Theta_\varphi$ be complementary to $\Phi_\varphi$.
The two estimates and the associate norm inequalities give
\[
 \|g\|_{\Theta_\varphi,Q}\simeq\|g\|_*
 \simeq\sup_{p\ge1}\frac{\|g\|_{L^p(\mu)}}{\widetilde{\varphi}(p)}
\]
with absolute constants, including when $\widetilde{\varphi}$ is bounded
and $\Theta_\varphi$ can be infinite.
Proposition~\ref{localor} with $\widetilde{\varphi}$ gives the local decomposition and the second
equality. For the first equality, use Theorem~\ref{general} and the idempotence of the envelope in
\eqref{envelope}.
\end{proof}

\begin{remark}
Local norms may differ even when the global spaces coincide.
Take $Q=(0,1)$ and $\varphi(p)=p^2$, so $\widetilde\varphi(p)=p$.
For $g(x)=\log^2(1/x)$ on $Q$, we have by Stirling's formula
$\|g-g_Q\|_{L^p(Q)}\simeq p^2$ as $p\to\infty$. By the local duality
in the proof of Proposition~\ref{localor}, the functional $h\mapsto\int_Q hg$ on bounded mean-zero
functions extends continuously to $X_Q$ when $\varphi(p)=p^2$. When $\varphi(p)=p$, a bounded
extension would have to be represented by $g$ modulo constants, contrary to the moment estimate
above.
Thus the local norms on bounded mean-zero functions cannot be equivalent,
although the two global spaces coincide with equivalent norms.
\end{remark}

\subsection{Power growth}

For $\gamma\ge0$ set $\Phi_\gamma(u)=u[\log(e+u)]^\gamma$.
For $\gamma>0$, writing $L=\log(e+u)$ gives
\[
 \Phi_\gamma''(u)=\frac{\gamma L^{\gamma-2}}{(e+u)^2}
        \big[2eL+u(L-1+\gamma)\big]\ge0.
\]
Thus $\Phi_\gamma$ is a Young function for every $\gamma\ge0$.
For $0\le\beta\le1$ a $\Phi_\beta$-atom on $Q$ satisfies
\begin{equation}\label{eq:atom}
 \operatorname{supp}a\subset Q,\qquad \int_Qa(x)\,dx=0,\qquad
 |Q|\|a\|_{\Phi_\beta,Q}\le1.
\end{equation}
If $\beta>1$, the envelope of $p^\beta$ is $p$, so that
$H^{(\beta)}=H^1$ by Corollary~\ref{cor:hardy-end}.
For $0\le\beta\le1$, the following result identifies the atomic
norm and the dual pairing in terms of \eqref{eq:atom}.

\begin{corollary}\label{main:momentatoms}
Let $0\le\beta\le1$. Then $H^{(\beta)}=H[\Phi_\beta]$ with equivalent
norms. More precisely,
\begin{equation}\label{eq:Hdefinition}
 \|f\|_{H^{(\beta)}}\simeq_n
 \inf\left\{\sum_j|\lambda_j|:
 f=\sum_j\lambda_j a_j\text{ in }L^1,\ a_j\text{ satisfies \eqref{eq:atom}}\right\}.
\end{equation}
Each $\Phi_\beta$-atom on $Q$ has a decomposition into moment atoms
on the same cube with uniformly summable coefficients. For every
$b\in\mathrm{BMO}^{(\beta)}$ and every such representation of $f$,
\begin{equation}\label{eq:pairing}
 \Lambda_b(f)=\sum_j\lambda_j\int_{Q_j}a_j(x)b(x)\,dx,
\end{equation}
where the series converges absolutely and its sum is independent of
the representation. Moreover,
\begin{equation}\label{eq:Hscale}
 H^{(0)}=L^1_0,\qquad H^{(1)}=H^1,\qquad
 H^{(\beta_2)}\subsetneq H^{(\beta_1)}
 \quad(0\le\beta_1<\beta_2\le1).
\end{equation}
\end{corollary}
\begin{proof}
If $\varphi(p)=p^\beta$, then $\widetilde{\varphi}=\varphi$.
By \eqref{phiestimate},
$\tfrac14\Phi_\beta\le\Phi_\varphi\le\Phi_\beta$.
Convexity gives
$\|h\|_{\Phi_\varphi,Q}\le\|h\|_{\Phi_\beta,Q}\le4\|h\|_{\Phi_\varphi,Q}$.
Theorem~\ref{canonicalatoms} now gives \eqref{eq:Hdefinition} and the
decomposition on $Q$.

To identify \eqref{eq:pairing} with $\Lambda_b$ in Theorem~\ref{general}, fix a single atom $a$
from \eqref{eq:atom} on $Q$. Write $a=\sum_k c_k u_k$ in $L^1$, where the $u_k$ are moment atoms
on $Q$ and $\sum_k|c_k|\lesssim_n1$. All the atoms use the same cube, so H\"older's inequality and
\eqref{ma} give
\[
 \sum_k |c_k|\int_Q |u_k|\,|b-b_Q|
 \le \|b\|_{\mathrm{BMO}^{(\beta)}}\sum_k|c_k| .
\]
The series for $a$ converges absolutely almost everywhere because $\|u_k\|_1\le1$. We may
therefore integrate term by term on $Q$ and use cancellation to obtain
\[
 \int_Q ab=\int_Q a(b-b_Q)=\sum_k c_k\int_Q u_k b=\Lambda_b(a).
\]
For a representation in \eqref{eq:Hdefinition}, the tails have $H^{(\beta)}$ norm at most
$C_n\sum_{j>N}|\lambda_j|$. Continuity of $\Lambda_b$ now gives \eqref{eq:pairing}, and the
single-atom bound gives absolute convergence. Thus the sum is independent of the representation.

The endpoint identities follow from Corollary~\ref{cor:hardy-end}.
If $\beta_1<\beta_2$, every moment atom for $\beta_2$ is admissible
for $\beta_1$. Equality of the spaces would imply equivalence of their
norms by the closed graph theorem. This contradicts the same corollary
since $p^{\beta_2-\beta_1}$ is unbounded.
\end{proof}

\begin{remark}

If $\beta=0$, the pairing is ordinary integration on $L^1_0$.
For $0<\beta\le1$, the product need not be integrable. Indeed, in
dimension one take $b=b_\beta$ from Example~\ref{ex:strict}. Choose
pairwise disjoint intervals $I_k=(e^{-2r_k},e^{-r_k})$ with
$r_k=3^{k/\beta}$, $k\ge1$. Let $a_k$ be the difference of the
indicators of the two halves of $I_k$, divided by $|I_k|$. These are
moment atoms at $p=1$. Then $f=\sum_{k\ge1}2^{-k}a_k\in H^{(\beta)}$,
whereas $\int |fb|\ge\sum_{k\ge1}2^{-k}r_k^\beta=\infty$.
\end{remark}

Hardy--Orlicz spaces occur in the decomposition of products of $H^1$
and $\mathrm{BMO}$ functions
\cite{BonamiGrellierKy,BonamiIwaniecJonesZinsmeister,KyHardy}.
Fang and Liu studied pointwise multipliers on Orlicz--Campanato
spaces \cite{FLMultipliers} and bilinear decompositions of products
of Orlicz--Hardy and Orlicz--Campanato functions \cite{FLProducts}.
In the maximal function approach
\cite{CalderonTorchinsky,LiangHuangYang,YangLiangKy}, the integrability
condition is imposed on a maximal function of the entire distribution.
If one requires this maximal function to belong to $L^{\Phi_\beta}$,
then $\Phi_\beta(u)\ge u$ implies $f\in H^1$. In \eqref{eq:atom},
$\Phi_\beta$ controls each atom separately, and the coefficients are
summed in $\ell^1$. The resulting space strictly contains $H^1$ for
$0\le\beta<1$. Also, $\Phi_\beta$ fails to have upper type one for
$\beta>0$, as $\Phi_\beta(u)/u$ is unbounded.

\Needspace{11\baselineskip}
\section{Real interpolation and the \texorpdfstring{$K$}{K}-functional}
\label{sec:interpolation}

\subsection{A formula for the \texorpdfstring{$K$}{K}-functional}

For a weight $w$ we use the characteristics
\[
 [w]_{A_1}=\|Mw/w\|_\infty,\qquad
 [w]_{A_2}=\sup_Q\left(\frac{1}{|Q|}\int_{Q} w\right)\left(\frac{1}{|Q|}\int_{Q}w^{-1}\right).
\]
For $p>1$, Shvartsman's formula \cite[Theorem~1.8]{Shv} gives
\[
 K(p,b)\simeq_n\sup_Q\big((b-b_Q)\ind_Q\big)^*(e^{-p}|Q|)
 \le e\,\omega_p(b),
\]
where the inequality follows from Chebyshev's inequality.
We include a direct proof that also yields the weight condition in
Theorem~\ref{generalK}.

\begin{lemma}\label{momentK}
If $b\in\mathrm{BMO}$ and $1\le p<\infty$, then
\[
 \omega_p(b)\simeq_n K(p,b).
\]
\end{lemma}
\begin{proof}
Given a decomposition $b=b_0+b_1$, apply \eqref{introjn} to $b_1$. To estimate the bounded summand, note that
\[
 \omega_p(b_0)\le 2\inf_{c\in\R}\|b_0-c\|_\infty=2\|b_0\|_{L^\infty/\R}.
\]
By the triangle inequality,
\[
 \omega_p(b)\le2\|b_0\|_{L^\infty/\R}+C_np\|b_1\|_{\mathrm{BMO}}.
\]

Taking the infimum gives $\omega_p(b)\lesssim_n K(p,b)$.
For the reverse inequality assume $\omega_p(b)>0$ and set
$\lambda=p/(2^{n+1}e\,\omega_p(b))$. Lemma~\ref{lem:comparison}
with $r=p$ yields
\[
 \left(\frac{1}{|Q|}\int_{Q} e^{\lambda b}\right)\left(\frac{1}{|Q|}\int_{Q} e^{-\lambda b}\right)
 =\left(\frac{1}{|Q|}\int_{Q} e^{\lambda(b-b_Q)}\right)
  \left(\frac{1}{|Q|}\int_{Q} e^{-\lambda(b-b_Q)}\right)
 \le e^{4p}.
\]
Thus $w=e^{\lambda b}\in A_2$ with $[w]_{A_2}\le e^{4p}$.

To obtain a quantitative form of Jones's factorization \cite{Jones},
we use Buckley's weighted maximal inequality \cite[Theorem~2.5]{Buckley}. If $w\in A_2$, then
\[
 \|MF\|_{L^2(w)}\le C_n[w]_{A_2}\|F\|_{L^2(w)}.
\]
This bound also applies to $w^{-1}$, as $[w^{-1}]_{A_2}=[w]_{A_2}$. For nonnegative $h\in L^2(\R^n)$, set
\[
 Sh=w^{-1/2}M(w^{1/2}h)+w^{1/2}M(w^{-1/2}h).
\]
For the first term we apply Buckley's inequality with weight $w^{-1}$. Thus
\[
 \|w^{-1/2}M(w^{1/2}h)\|_2
 =\|M(w^{1/2}h)\|_{L^2(w^{-1})}
 \le C_n[w]_{A_2}\|w^{1/2}h\|_{L^2(w^{-1})}
 =C_n[w]_{A_2}\|h\|_2,
\]
and the same estimate holds for the second term. Thus $S$ is
positive and sublinear, with $L^2$ operator bound at most
$C_n[w]_{A_2}$ after changing $C_n$. Choose $h>0$ almost everywhere
in $L^2$. The series
\[
 H=\sum_{j=0}^{\infty}(2C_n[w]_{A_2})^{-j}S^jh
\]
converges in $L^2$. Positivity, sublinearity, and monotone convergence
imply
\[
 SH\le\sum_{j=0}^{\infty}(2C_n[w]_{A_2})^{-j}S^{j+1}h
 =2C_n[w]_{A_2}(H-h)\le2C_n[w]_{A_2}H.
\]
On each cube $P$, by Cauchy--Schwarz,
\[
 \int_P w^{\pm1/2}H\le
 \left(\int_P w^{\pm1}\right)^{1/2}\left(\int_P H^2\right)^{1/2}<\infty .
\]
Both $u=w^{1/2}H$ and $v=w^{-1/2}H$ are therefore locally integrable. The definition of $S$ and the estimate for $SH$ give
\[
 Mu=M(w^{1/2}H)\le w^{1/2}SH\le2C_n[w]_{A_2}u,
\]
and similarly $Mv\le2C_n[w]_{A_2}v$. As $H\ge h>0$ almost everywhere, both weights are positive.
It follows that $u,v\in A_1$ with characteristics at most $2C_n[w]_{A_2}$ and $u/v=w$.
With $w=e^{\lambda b}$, taking logarithms yields
\[
 b=\frac1\lambda\left(\log\frac{u}{Mu}-\log\frac{v}{Mv}\right)
    +\frac1\lambda(\log Mu-\log Mv).
\]
By differentiation and the $A_1$ bounds, the first term has supremum norm at most
$2\lambda^{-1}\log(2C_n[w]_{A_2})$. The Coifman--Rochberg estimate \cite{CoifmanRochberg} for a
nonzero locally integrable function $F$ with $MF<\infty$ almost everywhere is
\[
 \|\log MF\|_{\mathrm{BMO}}\le C_n .
\]
For $u$ and $v$, this bounds the second term in $\mathrm{BMO}$ by $C_n/\lambda$. We have therefore
shown that whenever $\lambda>0$ and $e^{\lambda b}\in A_2$,
\begin{equation}\label{logfactor}
 K(p,b)\le C_n\lambda^{-1}\big(p+\log[e^{\lambda b}]_{A_2}\big),\qquad p\ge1 .
\end{equation}
If $\lambda=p/(2^{n+1}e\omega_p(b))$, then $\log[e^{\lambda b}]_{A_2}\le4p$ by \eqref{singleexp}.
We conclude that $K(p,b)\lesssim_n p/\lambda\lesssim_n\omega_p(b)$.
\end{proof}

\begin{theorem}\label{generalK}

Let $\varphi$ be a growth function and let $b\in L^1_{\mathrm{loc}}(\R^n)$. Then, with constants depending only on the dimension,
\[
 \|b\|_{\mathrm{BMO}^{(\varphi)}}\simeq
 \sup_{p\ge1}\frac{K(p,b;L^\infty/\R,\mathrm{BMO})}{\varphi(p)} .
\]
Equivalently, $b\in\mathrm{BMO}^{(\varphi)}$ if and only if there exists $A>0$ such that, for every $p\ge1$,
\begin{equation}\label{weightfamily}
 \left[\exp\left(\frac{pb}{A\varphi(p)}\right)\right]_{A_2}\le e^{4p}.
\end{equation}
The infimum of these $A$ is comparable to $\|b\|_{\mathrm{BMO}^{(\varphi)}}$.
\end{theorem}
\begin{proof}
Outside $\mathrm{BMO}$ both sides of the norm formula are infinite, as
$L^\infty/\R+\mathrm{BMO}=\mathrm{BMO}$. On $\mathrm{BMO}$ the formula follows from
Lemma~\ref{momentK}. If $0<\|b\|_{\mathrm{BMO}^{(\varphi)}}<\infty$, take
$A=2^{n+1}e\,\|b\|_{\mathrm{BMO}^{(\varphi)}}$. Then $p/(A\varphi(p))\le
p/(2^{n+1}e\,\omega_p(b))$, so \eqref{weightfamily} follows on multiplying the bounds in
\eqref{singleexp} for the two centered exponentials. Constants satisfy \eqref{weightfamily} for
every $A>0$.
For the converse, assume \eqref{weightfamily} and start with $p=1$. Jensen's inequality gives
$|Q|^{-1}\int_{Q} e^{\pm(b-b_Q)/A}\ge1$. The product of the two averages is at most $e^4$, so
\[
 \frac{1}{|Q|}\int_{Q} |b-b_Q|\le A\frac{1}{|Q|}\int_{Q}\big(e^{(b-b_Q)/A}+e^{-(b-b_Q)/A}\big)
 \le2Ae^4 .
\]
This yields $b\in\mathrm{BMO}$. At an arbitrary $p\ge1$, use \eqref{logfactor} with
$\lambda=p/(A\varphi(p))$ to obtain $K(p,b)\le5C_n A\varphi(p)$. The norm characterization
completes the argument.
\end{proof}

\subsection{Interpolation of the power spaces}

For a compatible Banach couple $(X_0,X_1)$ we take
\[
 \|f\|_{(X_0,X_1)_{\beta,r}}
 =\big\|p^{-\beta}K(p,f;X_0,X_1)\big\|_{L^r((0,\infty),dp/p)}
 \qquad(0<\beta<1,\ 1\le r\le\infty).
\]
For real interpolation of weak Hardy spaces associated with ball
quasi-Banach function spaces, see Wang et al. \cite{WYYZ}.

We recall the relation with the spaces $X_s$ of Abu-Shammala and
Torchinsky \cite[Section~2]{AT}. For $\beta=1/s$ their atoms correspond
to \eqref{ma} with $\varphi(p)=p^\beta$ and $p\ge2$.
If $1\le p<2$, then a moment atom satisfies
\[
 |Q|^{1/2}\|a\|_2\le |Q|^{1/p}\|a\|_{p'}\le1.
\]
Thus $2^{-\beta}a$ is admissible at $p=2$, proving $H^{(\beta)}=X_s$
with equivalent norms. For $1<s<\infty$ the estimate of \cite{AT} gives
\[
 K(p,f;H^1,L^1)\lesssim_s\min\{p,p^{1-1/s}\}\|f\|_{X_s}.
\]
Both $f$ and the $H^1$ summand have integral zero, so the $L^1$
summand belongs to $L^1_0$. Reversing the couple gives a uniform
bound for $p^{-\beta}K(p,f;L^1_0,H^1)$.
Theorem~\ref{thm:real-interpolation} gives the stronger integral estimate
\[
 \|f\|_{H^{(\beta)}}\simeq_{n,\beta}
 \int_0^\infty p^{-\beta}K(p,f;L^1_0,H^1)\,\frac{dp}{p}.
\]
\begin{proof}[Proof of Theorem~\ref{thm:real-interpolation}]
Dividing the comparison in Lemma~\ref{momentK} by $p^\beta$ and taking the supremum over $p\ge1$
recovers the growth norm up to dimensional constants. Smaller values of $p$ contribute at most
$\omega_1(b)$, as
$p^{-\beta}K(p,b)\le p^{1-\beta}\|b\|_{\mathrm{BMO}}\le\omega_1(b)$.
This proves the first assertion.

The predual argument uses regularity of $(L^1_0,H^1)$. The intersection is $H^1$, so it remains to
check density in $L^1_0$. Fix $\eta=\ind_{[0,1]^n}$. Given $f\in L^1_0$, set
\[
 g_j=f\ind_{\{|x|\le j,\,|f|\le j\}}\quad\text{and}\quad
 f_j=g_j-\eta\int_{\R^n}g_j.
\]
Then $f_j\in\mathcal D_0\subset H^1$ and
\[
 \|f-f_j\|_1\le\|f-g_j\|_1+
 \left|\int_{\R^n}(g_j-f)\right|\le2\|f-g_j\|_1\longrightarrow0.
\]
This establishes regularity. For a regular Banach couple $(X_0,X_1)$, the real interpolation
duality theorem \cite[Theorem~3.7.1]{BerghLofstrom} gives
\[
 [(X_0,X_1)_{\theta,1}]^*=(X_0^*,X_1^*)_{\theta,\infty}
 \qquad(0<\theta<1)
\]
with equivalent norms under the common pairing on $X_0\cap X_1$. In our case,
\[
 \big[(L^1_0,H^1)_{\beta,1}\big]^*
 =( (L^1_0)^*,(H^1)^*)_{\beta,\infty}
 =(L^\infty/\R,\mathrm{BMO})_{\beta,\infty}
 =\mathrm{BMO}^{(\beta)}
\]
with equivalent norms. To identify the dual couple, restrict each $b\in L^\infty/\R$ to $H^1$ by
integration. This functional agrees with the $\mathrm{BMO}$ pairing on $\mathcal D_0$ and hence on
$H^1$ by density. The same pairing occurs in Corollary~\ref{main:momentatoms}. Consequently, for
$f\in\mathcal D_0$,
\[
 \|f\|_{(L^1_0,H^1)_{\beta,1}}
 \simeq_{n,\beta}\sup_{\|b\|_{\mathrm{BMO}^{(\beta)}}\le1}
              \left|\int_{\R^n}f(x)b(x)\,dx\right|
 \simeq_{n,\beta}\|f\|_{H^{(\beta)}} .
\]
As the second interpolation index is finite, \cite[Theorem~3.4.2(b)]{BerghLofstrom} gives density
of $L^1_0\cap H^1=H^1$ in $(L^1_0,H^1)_{\beta,1}$. Finite sums of bounded $H^1$-atoms lie in
$\mathcal D_0$ and are dense in $H^1$. The inclusion of $H^1$ into the interpolation space is
continuous, as we see by integrating
\[
 K(p,h;L^1_0,H^1)\le\min(\|h\|_1,p\|h\|_{H^1}),
 \qquad h\in H^1.
\]
Moreover, $\mathcal D_0$ is dense in $H^{(\beta)}$ by Theorem~\ref{general} and
Corollary~\ref{main:momentatoms}. Both norms dominate a constant multiple of the $L^1$ norm.
Indeed, whenever $1\le p\le2$ and $f=f_0+f_1$, we have
\[
 \|f\|_1\le\|f_0\|_1+C_n\|f_1\|_{H^1}
 \le C_n(\|f_0\|_1+p\|f_1\|_{H^1}).
\]
Take the infimum over the decompositions and integrate over $[1,2]$ to obtain the lower bound.
Both completions of $\mathcal D_0$ thus give the same subspace of $L^1_0$.

\end{proof}

\begin{corollary}
Let $0\le\beta_0<\beta_1\le1$ and $0<\theta<1$. Set $\gamma=(1-\theta)\beta_0+\theta\beta_1$. Then, with equivalent norms,
\[
 (H^{(\beta_0)},H^{(\beta_1)})_{\theta,1}=H^{(\gamma)}\quad\text{and}\quad
 (\mathrm{BMO}^{(\beta_0)},\mathrm{BMO}^{(\beta_1)})_{\theta,\infty}=\mathrm{BMO}^{(\gamma)} .
\]
\end{corollary}
\begin{proof}
Write $X_{\sigma,r}=(X_0,X_1)_{\sigma,r}$ when $0<\sigma<1$, with $X_{0,r}=X_0$ and $X_{1,r}=X_1$.
At $r=1$ and $r=\infty$ the reiteration formula \cite[Theorem~3.5.3]{BerghLofstrom} reads
\[
 (X_{\beta_0,r},X_{\beta_1,r})_{\theta,r}
 = X_{(1-\theta)\beta_0+\theta\beta_1,r}.
\]
Apply this formula to $(L^1_0,H^1)$ with $r=1$ and to $(L^\infty/\R,\mathrm{BMO})$ with
$r=\infty$, using Theorem~\ref{thm:real-interpolation} and the endpoint identifications.
\end{proof}

\Needspace{9\baselineskip}
\subsection{A dyadic decomposition of the predual}

\begin{corollary}\label{predualdecomp}
Let $\varphi$ be a growth function. For $f\in L^1_0(\R^n)$,
\begin{equation}\label{introJ}
 \|f\|_{H^{(\varphi)}}\simeq_n
 \inf_{f=\sum_{j\ge0} h_j}\sum_{j\ge0}\varphi(2^j)
       \max\{\|h_j\|_1,2^{-j}\|h_j\|_{H^1}\},
\end{equation}
where the infimum runs over all $h_j\in H^1$ for which the series
converges to $f$ in $L^1$. Both sides may be infinite.
\end{corollary}
\begin{proof}
Let $Y$ be the space defined by the infimum in \eqref{introJ}. Whenever the sum on the right is finite,
\[
 \sum_{j\ge0}\|h_j\|_1\le
 \sum_{j\ge0}\varphi(2^j)\max\{\|h_j\|_1,2^{-j}\|h_j\|_{H^1}\}.
\]
Thus addition is continuous from the weighted $\ell^1$ sum into $L^1_0$. Each component is
complete because its norm is equivalent to the $H^1$ norm for fixed $j$. The kernel of addition is
closed, so the quotient $Y$ is complete. Partial sums converge in $Y$ and belong to $H^1$.
Conversely, placing $h$ in the zeroth component shows that
$\|h\|_Y\le \max\{\|h\|_1,\|h\|_{H^1}\}\le\|h\|_{H^1}$.

Fix $\Lambda\in Y^*$. Its restriction to $H^1$ is continuous by the inclusion just proved, so it
is represented by some $b\in\mathrm{BMO}$. A sequence with $h$ in the $j$th component and zeros
elsewhere gives
\[
 |\langle h,b\rangle|\le\|\Lambda\|_{Y^*}\varphi(2^j)\max\{\|h\|_1,2^{-j}\|h\|_{H^1}\}.
\]
To recover the full norm from these tests, take any representation $f=\sum_{j\ge0}h_j$ for which
the weighted sum is finite. The partial sums converge in $Y$. The preceding estimate then shows
that $\sum_j\langle h_j,b\rangle$ converges absolutely to $\Lambda(f)$. Bound each summand by the
norm of the corresponding restriction and take the infimum over representations to obtain
\[
 \|\Lambda\|_{Y^*}=\sup_{j\ge0}\frac1{\varphi(2^j)}
 \sup_{\substack{\|h\|_1\le1\\\|h\|_{H^1}\le 2^j}}|\langle h,b\rangle|.
\]

We claim that, uniformly for $p\ge1$,
\begin{equation}\label{JKdual}
 \sup_{\substack{\|h\|_1\le1\\\|h\|_{H^1}\le p}}|\langle h,b\rangle|
 \simeq_n K(p,b;L^\infty/\R,\mathrm{BMO}).
\end{equation}
A decomposition $b=b_0+b_1$ and the bounds $\|h\|_1\le1$ and $\|h\|_{H^1}\le p$ give
\[
 |\langle h,b\rangle|\le\|h\|_1\|b_0\|_{L^\infty/\R}
 +C_n\|h\|_{H^1}\|b_1\|_{\mathrm{BMO}}
 \le\|b_0\|_{L^\infty/\R}+C_np\|b_1\|_{\mathrm{BMO}}.
\]
Conversely, equip $L^1_0\times H^1$ with the norm
\[
 \|(u,v)\|=\max\{\|u\|_1,p^{-1}\|v\|_{H^1}\}.
\]
The unit ball of the diagonal consists precisely of the pairs $(h,h)$ satisfying the two
constraints in \eqref{JKdual}. By Hahn--Banach the functional $(h,h)\mapsto\langle h,b\rangle$
extends to the product with the same norm. Restricting the extension to the two coordinate axes,
we find $b_0\in L^\infty/\R$ and $b_1\in\mathrm{BMO}$ such that the extension acts by
\[
 (u,v)\longmapsto\int ub_0+\langle v,b_1\rangle.
\]
The suprema over $\|u\|_1\le1$ and $\|v\|_{H^1}\le p$ can be taken independently, so the extension
has norm comparable to $\|b_0\|_{L^\infty/\R}+p\|b_1\|_{\mathrm{BMO}}$. Testing on $(h,h)$ with
$h\in\mathcal D_0$ identifies $b=b_0+b_1$ modulo constants and proves \eqref{JKdual}.

The constants in \eqref{JKdual} are independent of $p$. For $2^j\le p<2^{j+1}$,
\[
 K(p,b)\le2K(2^j,b)\quad\text{and}\quad  \varphi(p)\ge\varphi(2^j).
\]
Consequently,
\[
 \|\Lambda\|_{Y^*}
 \simeq_n\sup_{j\ge0}\frac{K(2^j,b)}{\varphi(2^j)}
 \simeq_n\sup_{p\ge1}\frac{K(p,b)}{\varphi(p)}
 \simeq_n\|b\|_{\mathrm{BMO}^{(\varphi)}}.
\]
In this discretization we round $p$ down. This direction uses only
monotonicity and does not require a bound on $\varphi(2p)/\varphi(p)$.

It remains to show that each $b\in\mathrm{BMO}^{(\varphi)}$ defines a functional on the quotient.
The bounded truncations $b_N$ act by integration on $Y\subset L^1_0$, so the norm comparison just
proved applies to them.
By \eqref{eq:center}, $\omega_p(b_N)\le2\omega_p(b)$ for every $p\ge1$. In particular, uniformly in $N$,
\[
 \left|\int f b_N\right|\le C\|f\|_Y\|b\|_{\mathrm{BMO}^{(\varphi)}}.
\]
For $f\in\mathcal D_0$ the same bound holds with $b$ in place of $b_N$ by dominated convergence.
For $h\in H^1$ the inequality $\|h\|_Y\le\|h\|_{H^1}$
shows that approximating $h$ by finite sums of bounded atoms also
gives convergence in $Y$. As the partial sums of every such representation converge in $Y$, $\mathcal D_0$ is dense there.
The functional therefore extends uniquely to $Y$. Both duals now act on $\mathcal D_0$ by the same
pairing. Taking the supremum over their respective unit balls and using Theorem~\ref{general}, we
get
\[
 \|f\|_Y\simeq_n\sup_{\|b\|_{\mathrm{BMO}^{(\varphi)}}\le1}\left|\int fb\right|
 \simeq_n\|f\|_{H^{(\varphi)}},\qquad f\in\mathcal D_0.
\] Their completions agree in $L^1_0$.
\end{proof}

\Needspace{11\baselineskip}
\section{Endpoint bounds for Riesz transforms and fractional integrals}
\label{sec:linear}

We prove \eqref{introR} and Theorem~\ref{thm:fractional}. For Riesz
transform characterizations and fractional integrals in the
Orlicz--Hardy setting, see \cite{CaoRiesz,CaoFrac}.

The difference between \eqref{introR} and \eqref{eq:I-norm} can be
seen by testing both operators on the same function. Let $Q$ be the
unit cube centered at the origin and set
\begin{equation}\label{eq:common-test}
 f_\delta=\frac{\ind_{\delta Q}}{|\delta Q|}-\frac{\ind_Q}{|Q|},
 \qquad 0<\delta<1/2 .
\end{equation}
Since $|Q|=1$, $\operatorname{supp}f_\delta\subset Q$ and
$\int_Q f_\delta=0$, the function
$f_\delta/(\varphi(p)\|f_\delta\|_{p'})$ is a $\varphi$-atom
by \eqref{ma}. Thus, for every $1\le p<\infty$,
\begin{equation}\label{eq:common-norm}
 \|f_\delta\|_{H^{(\varphi)}}\le \varphi(p)\|f_\delta\|_{p'}
 \le \big(1+\delta^{-n/p}\big)\varphi(p).
\end{equation}
Indeed, $\|\ind_{\delta Q}/|\delta Q|\|_{p'}=|\delta Q|^{-1/p}
=\delta^{-n/p}$, also when $p=1$ and $p'=\infty$.

For $0<\alpha<n$ and $q=n/(n-\alpha)$, the annular estimates below
give, for all sufficiently small $\delta$,
\[
 \|R_j f_\delta\|_1\gtrsim_n\log(1/\delta),\qquad
 \|I_\alpha f_\delta\|_q\gtrsim_{n,\alpha}[\log(1/\delta)]^{1/q}.
\]
Taking $\delta=e^{-cp/n}$ with $c$ sufficiently large gives
$\delta^{-n/p}=e^c$ and $\log(1/\delta)=cp/n$. This choice yields
the powers $p$ and $p^{1/q}$ in \eqref{introR} and \eqref{eq:I-norm},
respectively.

\subsection{A single Riesz transform}

We use the normalization of $R_j$ in the introduction. In dimension one
$R_1$ is the Hilbert transform. We use the bilinear pairing $\int fg$
and write $T^*$ for the transpose of $T$.

\begin{proposition}\label{rieszendpoint}
Let $\varphi$ be a growth function. For each fixed $1\le j\le n$, the following assertions are equivalent.
In (1) the transform is initially defined on $\mathcal D_0$. In (2)
we use the usual extension to $L^\infty$ modulo constants, characterized by
$\langle f,R_jg\rangle=-\int (R_jf)g$ for $f\in H^1$ and $g\in L^\infty$.
\begin{enumerate}
 \item $R_j:H^{(\varphi)}(\R^n)\to L^1(\R^n)$ is bounded.
 \item $R_j:L^\infty(\R^n)\to\mathrm{BMO}^{(\varphi)}(\R^n)$ is bounded, where the image is understood modulo constants.
 \item $\inf_{p\ge1}\varphi(p)/p>0$.
\end{enumerate}
\end{proposition}
\begin{proof}
By Corollaries~\ref{end} and \ref{cor:hardy-end}, condition (3) implies $H^{(\varphi)}=H^1$ and
$\mathrm{BMO}^{(\varphi)}=\mathrm{BMO}$. The classical endpoint estimates are
\[
 \|R_j f\|_1\lesssim_n\|f\|_{H^1}
 \quad\text{and}\quad
 \|R_j g\|_{\mathrm{BMO}}\lesssim_n\|g\|_\infty .
\]
The first estimate is \eqref{endpointsintro} for $R_j$. The second follows by duality from $R_j^*=-R_j$.

Suppose (1) holds. Take $Q$ and $f_\delta$ as in \eqref{eq:common-test} and set
\[
 E_\delta=\{x:2\sqrt n\,\delta<|x|<1,\ x_j>|x|/2\}.
\]
For $x\in E_\delta$ and $y\in\delta Q$,
\[
 |y|\le\sqrt n\,\delta/2<|x|/4,\qquad
 x_j-y_j\ge |x|/4\quad\text{and}\quad  |x-y|\le5|x|/4 .
\]
The kernel therefore has a fixed sign on the domain of integration $\delta Q$, and
\[
 \frac{R_j(\ind_{\delta Q})(x)}{|\delta Q|}
 \gtrsim_n |x|^{-n}.
\]
To estimate the contribution of $\ind_Q$ on $E_\delta\subset B(0,1)$, we use Cauchy--Schwarz and the $L^2$ bound,
\[
 \int_{E_\delta}|R_j\ind_Q|
 \le |B(0,1)|^{1/2}\|R_j\ind_Q\|_2\lesssim_n1 .
\]
Using polar coordinates on the cone, we conclude that
\[
 \|R_j f_\delta\|_1
 \ge\frac1{|\delta Q|}\int_{E_\delta} R_j\ind_{\delta Q}
       -\int_{E_\delta}|R_j\ind_Q|
 \ge c'_n\int_{2\sqrt n\,\delta}^1\frac{dr}r-C_n
 \gtrsim_n\log(1/\delta)
\]
when $\delta$ is sufficiently small. In dimension one the same computation takes place on the
positive half-line.

Fix $c>0$ large enough, depending only on $n$, so that the preceding
lower bound holds for $\delta=e^{-cp/n}$ whenever $p\ge1$.
By (1) and \eqref{eq:common-norm},
\[
 \frac{cp}{n}=\log(1/\delta)
 \lesssim_n \|R_j f_\delta\|_1
 \le \|R_j\|_{H^{(\varphi)}\to L^1}(1+e^c)\varphi(p).
\]
Dividing by $p$ and taking the infimum over $p\ge1$ proves (3).

Finally suppose (2) holds. For $f\in\mathcal D_0$ and bounded compactly supported $g$, we use
skew-adjointness on $L^2$ and Theorem~\ref{general} to estimate
\[
 \left|\int_{\R^n}(R_j f)g\right|
 =\left|\int_{\R^n}f R_jg\right|
 \le\|f\|_{H^{(\varphi)}}\|R_jg\|_{\mathrm{BMO}^{(\varphi)}}
 \lesssim\|f\|_{H^{(\varphi)}}\|g\|_\infty .
\]
The cancellation of $f$ makes the integral independent of the representative of $R_jg$. Take
$g=\ind_{B(0,R)}\operatorname{sgn}(R_jf)$ and let $R\to\infty$. By monotone convergence,
\[
 \|R_j f\|_1\lesssim\|f\|_{H^{(\varphi)}} .
\]
Density of $\mathcal D_0$ proves (1).
\end{proof}

\begin{remark}
The necessity of the growth condition in \eqref{introR} depends on a lower bound for the Riesz
kernel on a cone. The usual upper estimates for Calder\'on--Zygmund kernels alone cannot give this
conclusion. Convolution with a smooth compactly supported kernel, for example, is bounded on
$L^1$.
\end{remark}

\subsection{The strong estimate for fractional integrals}

Fix $0<\alpha<n$ and $q=n/(n-\alpha)$. The condition $\Phi(u)\ge u$
implies $\|a\|_1\le1$ for every $\Phi$-atom. Hence $H[\Phi]$ embeds
into $L^1_0$, and the quotient argument in the proof of
Theorem~\ref{general} gives completeness. For $h\in L^1$ and a set $F$
of finite measure, Tonelli's theorem and radial monotonicity give
\begin{equation}\label{eq:potential-local}
 \int_F |I_\alpha h(x)|\,dx
 \le\int_{\R^n}|h(y)|\int_F|x-y|^{\alpha-n}\,dx\,dy
 \le C_{n,\alpha}|F|^{\alpha/n}\|h\|_1.
\end{equation}
In particular $I_\alpha h$ is defined almost everywhere.
\begin{proof}[Proof of \eqref{eq:I-Young} in Theorem~\ref{thm:fractional}]

\emph{Sufficiency.} Assume $\Phi(u)\ge c\,\Phi_{1/q}(u)$ for $u\ge u_0$, where $c>0$. By
translation and dilation it suffices to estimate an atom $a$ on
a cube $Q$ of volume one. Let $Q^*$ be its concentric dilate by
$4\sqrt n$. For fixed $x$, the integral of $|x-y|^{\alpha-n}$ over a set of prescribed measure is
largest on the ball centered at $x$. Applying this observation first to $E\subset Q$ and then,
after interchanging the integrals, to any set $F$ of finite measure, we find
\[
 \|I_\alpha\ind_E\|_\infty\le C_{n,\alpha}|E|^{\frac\alpha n}
 \quad\text{and}\quad
 \int_F I_\alpha\ind_E\le C_{n,\alpha}|E||F|^{\frac\alpha n}.
\]
Apply both estimates to a superlevel set $F$ of $I_\alpha\ind_E$ in $Q^*$. They give
\[
 (\ind_{Q^*} I_\alpha\ind_E)^*(s)
 \le C_{n,\alpha}\min\left\{
 |E|^{\frac\alpha n},\frac{|E|}{s^{\frac1q}}\right\}.
\]
When $0<|E|\le1$, the two terms agree at $s=|E|$. We split the integral at this point and use $1+q\alpha/n=q$ to get
\begin{align*}
 \|I_\alpha\ind_E\|_{L^q(Q^*)}^q
 &\lesssim_{n,\alpha}
 \int_0^{|E|}|E|^{q\alpha/n}\,ds+
 \int_{|E|}^{|Q^*|}|E|^q\frac{ds}{s}\\
 &=|E|^q\left(1+\log\frac{|Q^*|}{|E|}\right)
 \lesssim_n |E|^q\log\frac e{|E|}.
\end{align*}
Set $E_\lambda=\{y\in Q:|a(y)|>\lambda\}$. By positivity,
the layer-cake representation of $|a|$ and Minkowski's inequality,
\begin{align*}
 \|I_\alpha a\|_{L^q(Q^*)}
 &\le\int_0^\infty\|I_\alpha\ind_{E_\lambda}\|_{L^q(Q^*)}\,d\lambda
 \lesssim_{n,\alpha}\int_0^\infty |E_\lambda|
          \left[\log\frac e{|E_\lambda|}\right]^{1/q}d\lambda\\
 &\le\int_0^\infty\int_0^{|E_\lambda|}
       [\log(e/s)]^{1/q}\,ds\,d\lambda
 =\int_0^1 a^*(s)[\log(e/s)]^{1/q}\,ds .
\end{align*}
When $|E_\lambda|=0$, the integrand is zero. To obtain the last equality, use Tonelli's theorem and
$\int_0^\infty\ind_{\{s<|E_\lambda|\}}\,d\lambda=a^*(s)$.

The assumed lower bound for $u\ge u_0$ and monotonicity for $u<u_0$ give the following estimate
with $C=\max\{1,c^{-1},\Phi_{1/q}(u_0)\}$,
\[
 \Phi_{1/q}(u)\le C(1+\Phi(u))\qquad(u\ge0).
\]
For $\lambda>\|a\|_{\Phi,Q}$, convexity implies
\[
 \frac{1}{|Q|}\int_{Q}\Phi_{1/q}\left(\frac{|a|}{2C\lambda}\right)
 \le\frac1{2C}\frac{1}{|Q|}\int_{Q}\Phi_{1/q}\left(\frac{|a|}{\lambda}\right)
 \le\frac12\left(1+\frac{1}{|Q|}\int_{Q}\Phi\left(\frac{|a|}{\lambda}\right)\right)\le1 .
\]
In terms of the Luxemburg norm, this says
\[
 \|a\|_{\Phi_{1/q},Q}\le2C\|a\|_{\Phi,Q}\le2C .
\]
Fix $A>\|a\|_{\Phi_{1/q},Q}$. As $|Q|=1$, equimeasurability and the definition of the Luxemburg norm imply
\[
 \int_0^1 \frac{a^*(s)}A
 \left[\log\left(e+\frac{a^*(s)}A\right)\right]^{1/q}\,ds\le1.
\]
Where $a^*(s)>As^{-1/2}$ we have
$\log(e/s)\le3\log(e+a^*(s)/A)$. Splitting the integral over this set and its complement, we obtain
\begin{align*}
 \int_0^1 a^*(s)[\log(e/s)]^{1/q}\,ds
 &\le A\int_0^1s^{-1/2}[\log(e/s)]^{1/q}\,ds\\
 &\quad+3^{1/q}A\int_0^1\Phi_{1/q}\left(\frac{a^*(s)}A\right)ds
 \le C_q A .
\end{align*}
Letting $A\downarrow\|a\|_{\Phi_{1/q},Q}$, we obtain
\[
 \|I_\alpha a\|_{L^q(Q^*)}\le C_{n,\alpha}\|a\|_{\Phi_{1/q},Q}
 \le 2C_{n,\alpha}C .
\]

Outside $Q^*$ we use $\int_Q a=0$ and the mean value theorem to write
\[
 |I_\alpha a(x)|
 =\left|\int_Q\big(|x-y|^{\alpha-n}-|x-c_Q|^{\alpha-n}\big)a(y)\,dy\right|
 \le C_{n,\alpha}\ell(Q)|x-c_Q|^{\alpha-n-1}\|a\|_1 .
\]
Here $|y-c_Q|\le |x-c_Q|/4$ throughout the integral. Also $\|a\|_1\le1$ by the assumptions
$\Phi(u)\ge u$ and $|Q|=1$. Integration in polar coordinates gives
\[
 \int_{\R^n\setminus Q^*}|I_\alpha a(x)|^q\,dx
 \lesssim_{n,\alpha}\|a\|_1^q\int_1^\infty
 r^{n-1-q(n-\alpha+1)}\,dr
 \le\int_1^\infty r^{-q-1}\,dr=1/q .
\]
We return to a cube of arbitrary size by setting $\ell=\ell(Q)$ and $a_0(z)=\ell^na(c_Q+\ell z)$.
On the unit cube $Q_0$ centered at zero,
\[
 \|a_0\|_{\Phi,Q_0}=|Q|\|a\|_{\Phi,Q}\quad\text{and}\quad
 I_\alpha a_0(z)=\ell^{n-\alpha}I_\alpha a(c_Q+\ell z).
\]
Hence $\|I_\alpha a_0\|_q=\ell^{n-\alpha-n/q}\|I_\alpha a\|_q=\|I_\alpha a\|_q$.

Finally, take any atomic representation $f=\sum_j\lambda_j a_j$ in $L^1$ with $\sum_j|\lambda_j|<\infty$. Then
\[
 \left\|\sum_{j=N+1}^{M}\lambda_j I_\alpha a_j\right\|_q
 \lesssim\sum_{j=N+1}^{M}|\lambda_j|\longrightarrow0 .
\]

If $f_N$ denotes the $N$th partial sum and $G$ is the $L^q$ limit of
$I_\alpha f_N$, then \eqref{eq:potential-local} implies
\[
 \|G-I_\alpha f\|_{L^1(F)}
 \le |F|^{1-1/q}\|G-I_\alpha f_N\|_q
 +C_{n,\alpha}|F|^{\alpha/n}\|f_N-f\|_1\longrightarrow0 .
\]
Exhausting the space by cubes, we conclude that $G=I_\alpha f$ almost everywhere.
This argument uses no approximation in the local Luxemburg norm. The operator bound follows on
taking the infimum over all representations.

\emph{Necessity.} Take $f_\delta$ as in \eqref{eq:common-test}. Since
$|Q|=1$, we have $f_\delta=\delta^{-n}\ind_{\delta Q}-\ind_Q$.
It is supported in $Q$ and has integral zero. Dividing by its Luxemburg norm shows
that $f_\delta/\|f_\delta\|_{\Phi,Q}$ is a $\Phi$-atom, so
$\|f_\delta\|_{H[\Phi]}\le\|f_\delta\|_{\Phi,Q}$. Here
$\Phi^{-1}(s)=\inf\{u\ge0:\Phi(u)\ge s\}$. As $\|c\ind_E\|_{\Phi,Q}=|c|/\Phi^{-1}(|Q|/|E|)$, the triangle inequality implies
\[
 \|f_\delta\|_{H[\Phi]}
 \le\frac{\delta^{-n}}{\Phi^{-1}(\delta^{-n})}
       +\frac1{\Phi^{-1}(1)}.
\]
If $|x|\ge\sqrt n\,\delta$ and $y\in\delta Q$, then $|x-y|\le3|x|/2$. Thus
\[
 \frac1{|\delta Q|}\int_{\delta Q}\frac{dy}{|x-y|^{n-\alpha}}
 \ge(3/2)^{\alpha-n}|x|^{\alpha-n}.
\]
The contribution from the unit cube satisfies $\|I_\alpha\ind_Q\|_\infty\le C_{n,\alpha}$. Choose
$r_0>0$ small enough that $(3/2)^{\alpha-n}r_0^{\alpha-n}\ge2C_{n,\alpha}$. On the annulus $\sqrt
n\,\delta<|x|<r_0$, subtracting this contribution leaves at least half of the preceding lower
bound. For sufficiently small $\delta$ we obtain
\[
 \|I_\alpha f_\delta\|_q^q
 \gtrsim_{n,\alpha}\int_{\sqrt n\,\delta}^{r_0}
        r^{n-1-q(n-\alpha)}\,dr
 =\log\frac{r_0}{\sqrt n\,\delta}\gtrsim\log(1/\delta).
\]

Set $s=\delta^{-n}$ and compare this estimate with the upper bound for the atomic norm. We find
\[
 (\log s)^{1/q}\lesssim_{n,\alpha}
 \|I_\alpha\|_{H[\Phi]\to L^q}
 \left(\frac{s}{\Phi^{-1}(s)}+\frac1{\Phi^{-1}(1)}\right).
\]
Convexity and $\Phi(0)=0$ make $\Phi(u)/u$ nondecreasing.
The assumption $\Phi(u)\ge u$ makes the function $\Phi$ strictly increasing. In particular,
$s/\Phi^{-1}(s)\ge1/\Phi^{-1}(1)$ whenever $s\ge1$. Substituting $s=\Phi(u)$ now gives, for all
sufficiently large $u$,
\[
 u[\log(e+u)]^{1/q}
 \lesssim_{n,\alpha} u[\log\Phi(u)]^{1/q}
 \lesssim_{n,\alpha}\|I_\alpha\|_{H[\Phi]\to L^q}\Phi(u).
\]
As the operator norm is finite, $\Phi$ dominates
$\Phi_{1/q}$ up to a constant for all sufficiently large arguments.
This proves necessity.
\end{proof}
\begin{proof}[Proof of \eqref{eq:I-norm} in Theorem~\ref{thm:fractional}]

If $a$ is an atom in \eqref{ma} with exponent $p$, then
\[
 \frac{\varphi(p)}{p^{1/q}}\|a\|_{p'}
 \le p^{-1/q}|Q|^{-1/p}.
\]
The rescaled function $\varphi(p)a/p^{1/q}$ is therefore an atom for the growth function $p\mapsto p^{1/q}$.
By Corollary~\ref{main:momentatoms} and \eqref{eq:I-Young},
$\|I_\alpha a\|_q\lesssim_{n,\alpha}p^{1/q}/\varphi(p)$.
Suppose the supremum in \eqref{eq:I-norm} is finite. For every atomic
representation $f=\sum_j\lambda_j a_j$ with exponents $p_j$ we obtain,
by the convergence argument above,
\[
 \|I_\alpha f\|_q
 \le\sum_j|\lambda_j|\|I_\alpha a_j\|_q
 \lesssim_{n,\alpha}\sum_j|\lambda_j|\frac{p_j^{1/q}}{\varphi(p_j)}
 \le\left(\sup_{p\ge1}\frac{p^{1/q}}{\varphi(p)}\right)\sum_j|\lambda_j|.
\]
Taking the infimum over all such representations gives the upper bound.

For the lower bound, take $f_\delta$ as in \eqref{eq:common-test} with
$\delta=e^{-cp/n}$. Choose $c$ sufficiently large, depending only on
$n$ and $\alpha$, so that the annular estimate in the proof of
\eqref{eq:I-Young} holds for every $p\ge1$. By \eqref{eq:common-norm},
\[
 \|I_\alpha\|_{H^{(\varphi)}\to L^q}
 \ge\frac{\|I_\alpha f_\delta\|_q}{\|f_\delta\|_{H^{(\varphi)}}}
 \gtrsim_{n,\alpha}
 \frac{[\log(1/\delta)]^{1/q}}{(1+e^c)\varphi(p)}
 \simeq_{n,\alpha}\frac{p^{1/q}}{\varphi(p)}.
\]
Taking the supremum over $p$ proves \eqref{eq:I-norm}.
\end{proof}

\begin{example}
For $0<\beta<1$ and $\gamma\ge0$ take $\varphi(p)=p^\beta(1+\log p)^\gamma$. At $\beta=1/q$ the
estimate holds for every such $\gamma$. Replacing the logarithmic factor by its reciprocal with
$\gamma>0$ destroys boundedness at equality. In the latter case one may take the increasing
majorant $\sup_{1\le s\le p}s^\beta(1+\log s)^{-\gamma}$, which is equivalent at infinity to the
original expression.
\end{example}

\begin{remark}
The quantitative condition of Theorem~\ref{thm:fractional} depends only on $\widetilde{\varphi}$. In fact,
\begin{align*}
 \sup_{p\ge1}\frac{p^{1/q}}{\widetilde{\varphi}(p)}
 &=\sup_{1\le u\le p<\infty}\frac{u\,p^{1/q-1}}{\varphi(u)}
 =\sup_{u\ge1}\frac{u^{1/q}}{\varphi(u)} .
\end{align*}
For each fixed $u\ge1$, the maximum over $p\ge u$ occurs at $p=u$, as $1/q-1<0$. This agrees with
the criterion for $\Phi_\varphi$ in \eqref{eq:I-Young}.
\end{remark}

By \eqref{eq:I-norm}, boundedness requires
$\varphi(p)\gtrsim p^{1/q}$ for all $p\ge1$.
The preceding identity then gives $\widetilde\varphi(p)\gtrsim p^{1/q}$.
Theorem~\ref{general} yields $H^{(\varphi)}\hookrightarrow H^{(1/q)}$,
and \eqref{eq:I-norm} applies to $H^{(1/q)}$ itself.
This proves the maximality assertion following \eqref{introR}.
The inclusion $H^1\subsetneq H^{(1/q)}$ follows from \eqref{eq:Hscale}.

\Needspace{11\baselineskip}
\section{The fractional integral commutator at the Hardy endpoint}\label{sec:fractional-comm}

Throughout this section $0<\alpha<n$ and $q=n/(n-\alpha)$. For
$b\in L^1_{\mathrm{loc}}$ and $f\in\mathcal D_0$, both $f$ and $bf$
belong to $L^1$. Thus \eqref{eq:potential-local} defines
$[b,I_\alpha]f$ almost everywhere. For general $f\in H^{(\varphi)}$
we use the extension from $\mathcal D_0$ whenever it exists.

\subsection{The weak estimate on atoms}

For a moment atom the factor $1/\varphi(p)$ in \eqref{ma} compensates
for the growth of $\omega_p(b)$. We need a bound uniform in the
exponent of the atom.

\begin{lemma}\label{uniform}
Let $\varphi$ be a growth function, $0<\alpha<n$ and $q=n/(n-\alpha)$. If
$b\in\mathrm{BMO}^{(\varphi)}$ and $a$ is a $\varphi$-atom as in \eqref{ma}, then
\[
 \|[b,I_\alpha]a\|_{q,\infty}
 \lesssim_{n,\alpha}\|b\|_{\mathrm{BMO}^{(\varphi)}}.
\]
\end{lemma}
\begin{proof}
Constant symbols give the zero commutator. Otherwise, normalize $b$ to have
$\mathrm{BMO}^{(\varphi)}$ norm one and write $\ell=\ell(Q)$, $a_0(z)=\ell^na(c_Q+\ell z)$ and
$b_0(z)=b(c_Q+\ell z)$. A change of variables gives
\[
 [b_0,I_\alpha]a_0(z)=\ell^{n-\alpha}[b,I_\alpha]a(c_Q+\ell z).
\]
The identity $n-\alpha=n/q$ makes the weak $L^q$ quasi-norm invariant under this change of
variables. The norm in \eqref{growth} is unchanged as well, and \eqref{ma} now holds on the unit
cube centered at zero. We omit the subscripts and fix an exponent $p$ for which $a$ satisfies
\eqref{ma}. Set $Q^*=4\sqrt n Q$. Then
\[
 [b,I_\alpha]a=(b-b_Q)I_\alpha a-I_\alpha((b-b_Q)a)
 \quad\text{and}\quad \|(b-b_Q)a\|_1\le\varphi(p)\|a\|_{p'}\le1.
\]
To bound the second term, we use \eqref{eq:potential-local}. For $h\in L^1$ we have
\[
 \|I_\alpha h\|_{q,\infty}
 \le \sup_{0<|F|<\infty}|F|^{-1+1/q}\int_F|I_\alpha h|
 \lesssim_{n,\alpha}\|h\|_1.
\]
The middle expression defines a norm equivalent to the weak quasi-norm. Indeed, $G^*(s)\le s^{-1/q}\|G\|_{q,\infty}$ gives
\[
 \int_F |G|\le\int_0^{|F|}G^*(s)\,ds
 \le q'|F|^{1-1/q}\|G\|_{q,\infty}.
\]
In the reverse direction, any finite-measure subset $F$ of $\{|G|>\lambda\}$ satisfies
\[
 \lambda |F|^{1/q}\le |F|^{-1+1/q}\int_F|G|.
\]
Exhausting the level set and taking the supremum in $\lambda$ proves the reverse estimate. Thus
the middle expression above is an equivalent Banach norm. For completeness, a Cauchy sequence in
this norm is Cauchy in $L^1$ on every bounded cube. Its local limits agree on overlaps. Passing to
an almost everywhere convergent subsequence and applying Fatou's lemma on each $F$ shows
convergence to this limit in the stated norm.

Set $r=\max(p,2q)$. When $p\ge2q$, we have $\omega_r(b)\le\varphi(p)$. For $p<2q$ we use John--Nirenberg at the fixed exponent $2q$,
\[
 \omega_r(b)=\omega_{2q}(b)\le C_n 2q\|b\|_{\mathrm{BMO}}
 \le C_{n,\alpha}\varphi(p).
\]
Replacing the mean on the larger cube by $b_Q$ costs only a dimensional constant, as
\[
 |b_Q-b_{Q^*}|\le\frac{|Q^*|}{|Q|}\frac{1}{|Q^*|}\int_{Q^*}|b-b_{Q^*}|\le C_n .
\]
It follows that
\[
 \|b-b_Q\|_{L^r(Q^*)}\le C_{n,\alpha}\varphi(p)
\quad\text{and}\quad
 \|a\|_{r'}\le\|a\|_{p'}\le1/\varphi(p).
\]
For each $2q\le r<\infty$, define $s$ by $1/s=1/q-1/r$,
so $q<s\le2q$. We claim that
\begin{equation}\label{uniformpotential}
 \|I_\alpha a\|_{s,\infty}\le C_{n,\alpha}\|a\|_{r'},
 \qquad 2q\le r<\infty ,
\end{equation}
where $C_{n,\alpha}$ is independent of $r$. For $0<|F|<\infty$ let $R=|F|^{1/n}$. Split the
potential at distance $R$. For the near part, Young's convolution inequality implies
\[
 \left\|\int_{F\cap\{|x-y|<R\}}|x-y|^{\alpha-n}\,dy\right\|_{L^r_x}
 \le C_{n,\alpha} R^\alpha |F|^{1/r}.
\]
For the part where $|x-y|\ge R$, apply Minkowski's inequality and integrate in polar coordinates to get
\begin{align*}
 \left\|\int_{F\cap\{|x-y|\ge R\}}|x-y|^{\alpha-n}\,dy\right\|_{L^r_x}
 &\le |F|\left(\int_{|z|\ge R}|z|^{-r(n-\alpha)}\,dz\right)^{1/r}\\
 &= |F|\left(\frac{|S^{n-1}|R^{n-r(n-\alpha)}}{r(n-\alpha)-n}\right)^{1/r}
 \le C_n |F|^{\alpha/n+1/r},
\end{align*}
where we used $r(n-\alpha)\ge2n$. Consequently
\[
 \int_F |I_\alpha a|\le \int|a|I_\alpha\ind_F
 \le C_{n,\alpha}\|a\|_{r'}|F|^{1-1/s},
\]
where $1-1/s=\alpha/n+1/r$. Taking $F$ to be a finite-measure subset of $\{|I_\alpha a|>\lambda\}$
and exhausting this set proves \eqref{uniformpotential}. For $u\in L^r$ and $v\in L^{s,\infty}$,
the union of $\{|u|>u^*(\tau)\}$ and $\{|v|>v^*(\tau)\}$ has measure at most $2\tau$. Hence
\[
 (2\tau)^{1/q}(uv)^*(2\tau)
 \le 2^{1/q}\big(\tau^{1/r}u^*(\tau)\big)\big(\tau^{1/s}v^*(\tau)\big).
\]
Return to $r=\max(p,2q)$ with the corresponding $s$, and take $u=\ind_{Q^*}(b-b_Q)$ and
$v=I_\alpha a$. Using $\tau^{1/r}u^*(\tau)\le\|u\|_r$ and taking the supremum in $\tau$, we obtain
\[
 \|\ind_{Q^*}(b-b_Q)I_\alpha a\|_{q,\infty}
 \le 2^{1/q}\|b-b_Q\|_{L^r(Q^*)}\|I_\alpha a\|_{s,\infty}
 \lesssim_{n,\alpha} \varphi(p)\|a\|_{r'}\le C_{n,\alpha}.
\]

Consider the annulus $2^{j+1}Q^*\setminus2^jQ^*$ with $j\ge0$. The cancellation of $a$ and the
estimate outside $Q^*$ in the proof of \eqref{eq:I-Young} give
\[
 |I_\alpha a(x)|\le C_{n,\alpha}2^{-j(n-\alpha+1)}.
\]
Under our normalization, the John--Nirenberg estimate \eqref{introjn} reads
\[
 \omega_q(b)=\sup_P\left(\frac{1}{|P|}\int_{P}|b-b_P|^q\right)^{1/q}
 \le C_n q\|b\|_{\mathrm{BMO}}\le C_n q .
\]
For two successive dilates we have
\[
 |b_P-b_{2P}|\le\frac{|2P|}{|P|}\frac{1}{|2P|}\int_{2P}|b-b_{2P}|\le 2^n .
\]
Consequently
\[
 |b_{2^{j+1}Q^*}-b_Q|
 \le |b_{Q^*}-b_Q|+
 \sum_{i=0}^j|b_{2^{i+1}Q^*}-b_{2^iQ^*}|
 \le C_n+2^n(j+1).
\]
By the triangle inequality,
\[
 \|b-b_Q\|_{L^q(2^{j+1}Q^*)}
 \le C_n2^{jn/q}(q+j+1).
\]
Summing over the annuli and using $n/q=n-\alpha$, we obtain
\[
 \|(b-b_Q)I_\alpha a\|_{L^q(\R^n\setminus Q^*)}
 \lesssim_{n,\alpha}\sum_{j=0}^\infty
 2^{-j(n+1-\alpha)}2^{jn/q}(q+j+1)
 =\sum_{j=0}^\infty 2^{-j}(q+j+1)<\infty .
\]
Combining this with the weak estimate on $Q^*$ and the estimate for $I_\alpha((b-b_Q)a)$ proves the lemma.
\end{proof}
\begin{proof}[Proof of Theorem~\ref{fixed} (sufficiency)]
The truncation $b_N=\max(-N,\min(b,N))$ satisfies
\[
 \|b_N\|_{\mathrm{BMO}^{(\varphi)}}\le2\|b\|_{\mathrm{BMO}^{(\varphi)}}.
\]
Each truncated commutator $[b_N,I_\alpha]$ is bounded from $L^1$ to $L^{q,\infty}$ with norm at
most $C_{n,\alpha}N$. Thus on any atomic representation of $f\in\mathcal D_0$ it agrees with the
sum of the images. Applying Lemma~\ref{uniform} to each atom and summing in the equivalent Banach
norm, we obtain
\[
 \sup_N\|[b_N,I_\alpha]f\|_{q,\infty}
 \lesssim_{n,\alpha}\|b\|_{\mathrm{BMO}^{(\varphi)}}
 \inf_{f=\sum_j\lambda_j a_j}\sum_j|\lambda_j|.
\]
On $\mathcal D_0$ we have $b_N f\to bf$ in $L^1$ by dominated
convergence. The weak $(1,q)$ bound for $I_\alpha$ gives convergence
of the corresponding potentials in measure and hence almost everywhere
along a subsequence. Also $b_N I_\alpha f\to b I_\alpha f$ almost everywhere. For any measurable
$F$ with $0<|F|<\infty$, Fatou's lemma along this subsequence implies
\[
 |F|^{-1+1/q}\int_F|[b,I_\alpha]f|
 \le\liminf_{k\to\infty}|F|^{-1+1/q}\int_F|[b_{N_k},I_\alpha]f|
 \lesssim_{n,\alpha}\|b\|_{\mathrm{BMO}^{(\varphi)}}\|f\|_{H^{(\varphi)}}.
\]
Taking the supremum over $F$ proves the bound on $\mathcal D_0$. Density gives a unique extension
to $H^{(\varphi)}$. We next check that
it agrees with the integral formula on every moment atom $a$, even
when $a$ is unbounded. In that case the centered truncations $a_N$
from Theorem~\ref{general} converge to $a$ both in $H^{(\varphi)}$
and in $L^{p'}(Q)$. As $b\in L^p(Q)$, we have $ba_N\to ba$ in $L^1$.
By the weak $(1,q)$ bound, $I_\alpha a_N$ and $I_\alpha(ba_N)$ converge in measure to the
respective potentials of $a$ and $ba$. The extended commutator also converges in measure on this
sequence by continuity. Passing to a common almost everywhere convergent subsequence identifies
its value at $a$ with $bI_\alpha a-I_\alpha(ba)$.
\end{proof}

\subsection{Necessity of the oscillation condition}

The cancellation $\int f=0$ improves the decay of $I_\alpha f$ by one
power of $|x|$. We first gain one further power by assuming that
$\int yf(y)\,dy=0$. This allows us to control the term $b(x)I_\alpha f(x)$
on a portion of each large annulus, even before we know that
$b\in\mathrm{BMO}$.

Write $d=n-\alpha$.
\begin{lemma}\label{remote}
Let $0<\alpha<n$, $q=n/(n-\alpha)$ and $b\in L^1_{\mathrm{loc}}(\R^n)$. Suppose that
$[b,I_\alpha]g\in L^{q,\infty}$ for every $g\in\mathcal D_0$. If $f\in\mathcal D_0$ and $\int
yf(y)\,dy=0$, then
\[
 \left|\int bf\right|\le C_{n,\alpha}\|[b,I_\alpha]f\|_{q,\infty}.
\]
\end{lemma}
\begin{proof}
Fix $g(y)=y_1\ind_{B(0,1)}(y)$. For any compactly supported integrable $h$ and $|x|$ larger than
twice the support radius, Taylor expansion of the kernel at $x$ takes the form
\begin{align}
 I_\alpha h(x)
 &=|x|^{-d}\int h+
 d|x|^{-d-2}x\cdot\int yh(y)\,dy+\mathcal R_h(x),\label{expansion}\\
 |\mathcal R_h(x)|&\le C_{n,\alpha}|x|^{-d-2}\int |y|^2|h(y)|\,dy .\notag
\end{align}
To see this, write $k(z)=|z|^{-d}$. Then
\[
 \partial_i k(z)=-dz_i|z|^{-d-2}\quad\text{and}\quad
 \partial_{ij}k(z)=d(d+2)z_i z_j|z|^{-d-4}-d\delta_{ij}|z|^{-d-2}.
\]
Along the segment of integration, each $y$ in the support of $h$ satisfies $|x-\theta y|\ge |x|/2$
for $0\le\theta\le1$. Taylor's formula gives
\[
 \left|k(x-y)-k(x)+\nabla k(x)\cdot y\right|
 =\left|\int_0^1(1-\theta)y^{\mathsf T} D^2k(x-\theta y)y\,d\theta\right|
 \le C_{n,\alpha}|y|^2|x|^{-d-2}.
\]
Integration against $h$ proves \eqref{expansion}. For our choice of $g$, symmetry gives $\int
yg(y)\,dy=a_ne_1$, where $a_n=\int_{B(0,1)}y_1^2\,dy>0$. On the cone segment
\[
 E_R=\{R<|x|<2R,\ x_1>|x|/2\}
\]
we have, for all sufficiently large $R$,
\[
 |I_\alpha g(x)|
 \ge da_n x_1|x|^{-d-2}-C_{n,\alpha}|x|^{-d-2}
 \ge (da_n/2)|x|^{-d-1}-C_{n,\alpha}|x|^{-d-2}
 \gtrsim_{n,\alpha}R^{-d-1}.
\]
Moreover, for $R>2$,
\[
 |I_\alpha(bg)(x)|\le (R-1)^{-d}\int_{B(0,1)}|b(y)g(y)|\,dy
 \le C_{b,g}R^{-d}.
\]
We have $|E_R|=R^n|E_1|$. For $A>0$,
\[
 |\{x\in E_R:|[b,I_\alpha]g(x)|>A R^{-d}\}|
 \le A^{-q}R^n\|[b,I_\alpha]g\|_{q,\infty}^q.
\]
Choose $A>0$ with $A^q\ge 2\|[b,I_\alpha]g\|_{q,\infty}^q/|E_1|$. The remaining set $F_R$ has
measure at least $|E_R|/2$, and on $F_R$ we obtain
\[
 |b(x)|\le\frac{|[b,I_\alpha]g(x)|+|I_\alpha(bg)(x)|}{|I_\alpha g(x)|}
 \le C_{b,g,\alpha}R.
\]
Although the constant may depend on $b$ and $g$, the vanishing first moments of $f$ contribute an
extra factor $R^{-1}$. The term containing this constant therefore tends to zero. Indeed,
\[
 |I_\alpha f(x)|\le C_f R^{-d-2}\quad\text{and}\quad
 \left|I_\alpha(bf)(x)-|x|^{-d}\int bf\right|\le C_{b,f}R^{-d-1}.
\]
Consequently on $F_R$,
\[
 \left|[b,I_\alpha]f(x)+|x|^{-d}\int bf\right|
 \le C_{b,f,g,\alpha}R^{-d-1}.
\]
If $M=|\int bf|>0$, choose $R$ so large that the error is at
most $M(2R)^{-d}/2$. Then
\[
 F_R\subset\{x:|[b,I_\alpha]f(x)|>2^{-d-2}MR^{-d}\}
 \quad\text{up to a null set}.
\]
As $|F_R|\ge |E_1|R^n/2$, it follows that
\[
 \|[b,I_\alpha]f\|_{q,\infty}
 \ge 2^{-d-2}R^{-d}\left|\int bf\right|\,|F_R|^{1/q}
 \gtrsim_{n,\alpha}\left|\int bf\right|.
\]
The powers of $R$ cancel by the identity $d=n/q$. Only $n$ and $\alpha$ enter the final constant.
\end{proof}
\begin{proof}[Proof of Theorem~\ref{fixed} (necessity)]
Denote the weak operator norm by $N$. On the subspace of $\mathcal D_0$ annihilating all first
moments the functional $f\mapsto\int bf$ has norm at most $C_{n,\alpha}N$ in $H^{(\varphi)}$ by
Lemma~\ref{remote}. Denote this subspace by $V$ and the functional by $\ell_V$. The Hahn--Banach
extension $\Lambda$ satisfies
\[
 \Lambda|_V=\ell_V\quad\text{and}\quad
 \|\Lambda\|_{(H^{(\varphi)})^*}=\|\ell_V\|_{V^*}\le C_{n,\alpha}N .
\]
By Theorem~\ref{general} there exists $b_0\in\mathrm{BMO}^{(\varphi)}$ with
\[
 \|b_0\|_{\mathrm{BMO}^{(\varphi)}}\lesssim_{n,\alpha}N\quad\text{and}\quad
 \int (b-b_0)f=0
\]
on that subspace. It follows that $b-b_0$ is affine. To verify this, define
$L(h)=\int yh(y)\,dy$ for $h\in\mathcal D_0$. The functional
$h\mapsto\int(b-b_0)h$ vanishes on $\ker L$ and hence factors
through $L(\mathcal D_0)$. Choose $\eta\in C_c^\infty(\R^n)$ with
$\int\eta=1$. For each $j$, the function $h_j=-\partial_j\eta$
belongs to $\mathcal D_0$ and satisfies $L(h_j)=e_j$. Hence
$L(\mathcal D_0)=\R^n$. There is consequently $\xi\in\R^n$ such
that
\[
 \int(b-b_0)h=\xi\cdot\int yh(y)\,dy,
 \qquad h\in\mathcal D_0.
\]
Set $g=b-b_0-\xi\cdot x$. Then $g$ annihilates every bounded,
compactly supported function of integral zero. Fix
$\zeta\in C_c^\infty$ with $\int\zeta=1$. For any bounded,
compactly supported $h$, the function
$h-(\int h)\zeta$ has integral zero, and therefore
\[
 \int gh=\left(\int g\zeta\right)\int h.
\]
It follows that $g$ is constant almost everywhere, proving
$b-b_0=c+\xi\cdot x$.

Adding a constant to the symbol leaves the commutator unchanged. To examine the linear term, observe that on $\mathcal D_0$,
\[
 [\ell,I_\alpha]h=[b,I_\alpha]h-[b_0,I_\alpha]h\quad\text{where}\quad  \ell(x)=\xi\cdot x .
\]
Sufficiency and the equivalent Banach norm on weak $L^q$ give
\[
 \|[\ell,I_\alpha]h\|_{q,\infty}
 \lesssim_{n,\alpha}(N+\|b_0\|_{\mathrm{BMO}^{(\varphi)}})\|h\|_{H^{(\varphi)}}
 \lesssim_{n,\alpha}N\|h\|_{H^{(\varphi)}}.
\]
Suppose $\xi\ne0$ and take $h=\ell\ind_{B(0,1)}$. At the origin,
\[
 [\ell,I_\alpha]h(0)=-\int_{B(0,1)}|y|^{-d}\ell(y)^2\,dy<0 .
\]
Both potentials are continuous by local integrability of the kernel and translation continuity in
local $L^1$. For $h_\rho(x)=\rho^{-n}h(x/\rho)$ the atomic norm is invariant under dilation, that
is, $\|h_\rho\|_{H^{(\varphi)}}=\|h\|_{H^{(\varphi)}}$. Indeed, if $a$ is an atom on $Q$ of
exponent $p$, then $a_\rho(x)=\rho^{-n}a(x/\rho)$ is supported on $Q_\rho=\{\rho y:y\in Q\}$. As
$|Q_\rho|=\rho^n|Q|$, we have
\[
 \int a_\rho=0\quad\text{and}\quad
 \|a_\rho\|_{p'}=\rho^{-n/p}\|a\|_{p'}
 \le |Q_\rho|^{-1/p}/\varphi(p).
\]
Apply this scaling to each atomic representation, first with $\rho$ and then with $1/\rho$. The
commutator itself scales differently,
\begin{align*}
 [\ell,I_\alpha]h_\rho(\rho x)
 &=\int_{\R^n}(\ell(\rho x)-\ell(y))|\rho x-y|^{-d}\rho^{-n}h(y/\rho)\,dy\\
 &=\rho^{1-d}\int_{\R^n}(\ell(x)-\ell(z))|x-z|^{-d}h(z)\,dz .
\end{align*}
As $n/q=d$,
\[
 [\ell,I_\alpha]h_\rho(\rho x)=\rho^{1-d}[\ell,I_\alpha]h(x)
 \quad\text{and}\quad
 \|[\ell,I_\alpha]h_\rho\|_{q,\infty}=\rho\|[\ell,I_\alpha]h\|_{q,\infty}.
\]
Continuity and the strict inequality at zero imply
$\|[\ell,I_\alpha]h\|_{q,\infty}>0$. Letting $\rho\to\infty$ contradicts the uniform bound on the
dilates of $h$. Hence $\xi=0$, and $b$ and $b_0$ have the same growth $\mathrm{BMO}$ norm.
\end{proof}

\Needspace{13\baselineskip}
\subsection{Annular averages and the strong estimate}

For $b\in\mathrm{BMO}$ the averages of $b$ grow at most logarithmically
on concentric dilates. We can therefore use the full annulus and omit
the condition on the first moments of $f$. For $R>0$, set
$A_R=\{x\in\R^n:R<|x|<2R\}$.

\begin{proposition}\label{annlimit}
Let $0<\alpha<n$, $d=n-\alpha$, $q=n/d$, $b\in\mathrm{BMO}$ and $f\in\mathcal D_0$. Then
\begin{equation}\label{recovery}
 \lim_{R\to\infty}
 \frac{1}{|A_R|}\int_{A_R}
 \left||x|^d[b,I_\alpha]f(x)+\int_{\R^n}bf\right|\,dx=0 .
\end{equation}
If $b\in\mathrm{BMO}^{(\varphi)}$, the same limit holds for every $f\in H^{(\varphi)}$ with $\int
bf$ replaced by $\Lambda_b(f)$ and the commutator interpreted as its bounded extension. Moreover,
for $b\in\mathrm{BMO}^{(\varphi)}$,
\begin{align*}
 \|[b,I_\alpha]\|_{H^{(\varphi)}\to L^{q,\infty}}
 &\simeq_{n,\alpha}
 \sup_a\lim_{R\to\infty}
 \frac{1}{|A_R|}\int_{A_R}|x|^d|[b,I_\alpha]a(x)|\,dx ,
\end{align*}
where the supremum is over all bounded $\varphi$-atoms in \eqref{ma}.
\end{proposition}
\begin{proof}
First take $f\in\mathcal D_0$ and choose a cube $P$ centered at zero containing its support.
Subtract $b_P$ from $b$. Neither term of \eqref{recovery} changes, by $\int f=0$. For $R$ greater
than twice the diameter of $P$ and $R<|x|<2R$, we use the mean value theorem in the form
\begin{align*}
 |x|^d|I_\alpha f(x)|&\le C_{n,\alpha}R^{-1}\int_P |y||f(y)|\,dy\\
 \left||x|^d I_\alpha(bf)(x)-\int bf\right|
 &\le C_{n,\alpha}R^{-1}\int_P|y||b(y)f(y)|\,dy .
\end{align*}
Choose the smallest integer $k$ such that $2^kP$ contains the annulus. As $|2^kP|\simeq_n R^n$, telescoping the averages gives
\[
 \frac{1}{|A_R|}\int_{A_R}|b(x)|\,dx
 \lesssim_n \frac{1}{|2^kP|}\int_{2^kP}|b-b_{2^kP}|
 +\sum_{i=0}^{k-1}|b_{2^{i+1}P}-b_{2^iP}|
 \lesssim_n(1+k)\|b\|_{\mathrm{BMO}}.
\]
The resulting error is $O_{P,b,f,n,\alpha}((1+\log R)/R)$.
The following estimate is uniform in $R>0$.
\[
 \frac{1}{|A_R|}\int_{A_R}|x|^d|G(x)|\,dx
 \le q'(2R)^d|A_R|^{-1/q}\|G\|_{q,\infty}
 \lesssim_{n,\alpha}\|G\|_{q,\infty}.
\]
Now take $b\in\mathrm{BMO}^{(\varphi)}$ and $f\in H^{(\varphi)}$.
Approximate $f$ by $f_j\in\mathcal D_0$ in $H^{(\varphi)}$. By this estimate, the weak bound
already proved and Theorem~\ref{general}, replacing $f$ by $f_j$ changes the average in the
extended formula by at most
$C_{n,\alpha}\|b\|_{\mathrm{BMO}^{(\varphi)}}\|f-f_j\|_{H^{(\varphi)}}$.
Passing first to $R\to\infty$ and then to $j\to\infty$ proves the limit without assuming global integrability of $bf$.

For each bounded atom in the statement, the reverse triangle inequality implies
\[
 \left|\frac{1}{|A_R|}\int_{A_R}|x|^d|[b,I_\alpha]a(x)|\,dx-\left|\int ab\right|\right|
 \le\frac{1}{|A_R|}\int_{A_R}\left||x|^d[b,I_\alpha]a(x)+\int ab\right|\,dx .
\]
By \eqref{recovery} the right-hand side tends to zero. Each limit in the norm formula is therefore $|\int ab|$.

By cancellation and H\"older's inequality,
\[
 \left|\int ab\right|
 \le\|a\|_{p'}\,|Q|^{1/p}
 \left(\frac{1}{|Q|}\int_{Q}|b-b_Q|^p\right)^{1/p}
 \le\|b\|_{\mathrm{BMO}^{(\varphi)}} .
\]
For the lower bound, choose a bounded function $g$ on $Q$ with $\|g\|_{p'}\le1$. Then
\[
 a=\frac{(g-g_Q)\ind_Q}{2\varphi(p)|Q|^{1/p}}
\]
is a bounded moment atom. Consequently
\[
 \frac{1}{\varphi(p)|Q|^{1/p}}\left|\int_Q(b-b_Q)g\right|
 \le2\sup_a\left|\int ab\right|.
\]
If $p>1$, bounded functions are dense in $L^{p'}(Q)$, and if $p=1$
one may take $g=\operatorname{sgn}(b-b_Q)$. The supremum over $g$
thus replaces the numerator by $\|b-b_Q\|_{L^p(Q)}$.
Taking the supremum over $Q,p$ and using the norm comparison
\eqref{eq:weak-equivalence} proved above gives the assertion.
\end{proof}

\begin{proof}[Proof of Theorem~\ref{fixed} (strong type)]
Suppose that $[b,I_\alpha]$ maps $H^{(\varphi)}$ boundedly into $L^q$.
Since $L^q\subset L^{q,\infty}$, the necessity proved above yields
$b\in\mathrm{BMO}^{(\varphi)}$. Fix a bounded $\varphi$-atom $a$
and set $G=[b,I_\alpha]a$. By H\"older's inequality and $d=n/q$,
\[
 \begin{aligned}
 \frac{1}{|A_R|}\int_{A_R}|x|^d|G(x)|\,dx
 &\le (2R)^d |A_R|^{-1/q}\|G\|_{L^q(A_R)}\\
 &\le C_{n,\alpha}\left(\int_{|x|>R}|G(x)|^q\,dx\right)^{1/q}.
 \end{aligned}
\]
The last expression tends to zero as $R\to\infty$ since $G\in L^q$.
Proposition~\ref{annlimit} therefore gives
$\|[b,I_\alpha]\|_{H^{(\varphi)}\to L^{q,\infty}}=0$.
By \eqref{eq:weak-equivalence}, $b$ is constant almost everywhere.
Conversely, every constant commutes with $I_\alpha$.
\end{proof}

\Needspace{10\baselineskip}
\subsection{Two growth functions}

\begin{corollary}\label{cor:two-growth}
For growth functions $\varphi_1$ and $\varphi_2$,
\begin{equation}\label{indices}
 \sup_{\|b\|_{\mathrm{BMO}^{(\varphi_2)}}\le1}
 \|[b,I_\alpha]\|_{H^{(\varphi_1)}\to L^{q,\infty}}
 \simeq_{n,\alpha}\sup_{p\ge1}
 \frac{\widetilde{\varphi}_2(p)}{\widetilde{\varphi}_1(p)} .
\end{equation}
If $\varphi_i(p)=p^{\beta_i}$ with $0\le\beta_i\le1$, the supremum
is finite if and only if $\beta_2\le\beta_1$.
\end{corollary}
\begin{proof}

The two constants in Theorem~\ref{fixed} depend only on $n$ and $\alpha$. Hence
\[
 \sup_{\|b\|_{\mathrm{BMO}^{(\varphi_2)}}\le1}
 \|[b,I_\alpha]\|_{H^{(\varphi_1)}\to L^{q,\infty}}
 \simeq_{n,\alpha}\sup_{\|b\|_{\mathrm{BMO}^{(\varphi_2)}}\le1}
       \|b\|_{\mathrm{BMO}^{(\varphi_1)}}
 \simeq_{n,\alpha}\sup_{p\ge1}
       \frac{\widetilde{\varphi}_2(p)}{\widetilde{\varphi}_1(p)}
\]
by \eqref{embednorm}. If the last supremum is infinite, the bounded
symbols in Lemma~\ref{cut}, normalized in $\mathrm{BMO}^{(\varphi_2)}$,
produce arbitrarily large commutator norms. To obtain a single symbol
for which the commutator is unbounded on $H^{(\varphi_1)}$, take the
function constructed for $\varphi_2$ in Proposition~\ref{single} and
extend it to $\R^n$ as a function of the first coordinate alone.
\end{proof}

\begin{example}
Let $\varphi_i(p)=p^{\beta_i}(1+\log p)^{\gamma_i}$ with $0\le\beta_i<1$ and $\gamma_i\ge0$. The bound
\[
 \sup_{u\ge1}u^{\beta_i-1}(1+\log u)^{\gamma_i}<\infty
\]
implies $\widetilde{\varphi}_i\simeq\varphi_i$. Indeed, for $s=up\ge p$, the ratio of
$\varphi_i(s)/s$ to $\varphi_i(p)/p$ is bounded by the expression inside this supremum. The claim
follows by taking the infimum over $1\le p\le s$. Thus the family in \eqref{indices} is bounded
exactly when either $\beta_2<\beta_1$ or $\beta_2=\beta_1$ and $\gamma_2\le\gamma_1$. If
$\beta_i=1$, then $\widetilde{\varphi}_i(p)=p$ for all $\gamma_i\ge0$.
\end{example}

\begin{remark}
For comparison with \eqref{eq:weak-equivalence}, set $B(u)=u\log(e+u)$
and $\Psi_\alpha(u)=[u\log(e+u^{\alpha/n})]^q$.

The unweighted endpoint estimate of Cruz-Uribe and Fiorenza
\cite[Theorem~1.1]{CF} for bounded, compactly supported inputs reads
\[
 |\{x:|[b,I_\alpha]f(x)|>\lambda\}|
 \le C_{n,\alpha}\Psi_\alpha\left(
 \int_{\R^n} B\left(\frac{\|b\|_{\mathrm{BMO}}|f|}{\lambda}\right)\,dx\right).
\]
Wen and Wu \cite[Theorem~1.16]{WW}, with $w=1$, exhibited a symbol
outside $\mathrm{BMO}$ for which the same form of estimate holds
with a fixed constant in place of $\|b\|_{\mathrm{BMO}}$.
The modular estimate alone therefore cannot characterize the symbol class.
\end{remark}

\Needspace{11\baselineskip}
\section{Norm growth of the commutator with a fixed Riesz transform}\label{sec:commutators}

We prove Theorem~\ref{sharp}. For $p\ge2$ we estimate
$\|[b,R_j]\|_{L^p\to L^p}$ from below by testing on two subsets of a
cone. The upper bound follows from a sparse estimate and holds for a
larger class of operators. The identity $R_j^*=-R_j$ then gives the
result for $1<p<2$.

\subsection{The lower bound}

If $b\in L^1_{\mathrm{loc}}$ and $f$ is bounded and compactly
supported, we interpret $R_j(bf)$ by the weak $(1,1)$ extension of
$R_j$ (see \cite{Grafakos}). Thus $[b,R_j]f$ is defined almost everywhere. Its operator norm
is understood to be infinite if there is no bounded extension to $L^p$.
For the use of medians in commutator estimates, see
\cite[Section~4]{Hy}. We use the measure $|y-c_Q|^{-n}\,dy$ on a cone whose
outer radius depends on $p$.

\begin{lemma}\label{lem:cone}
For $b\in L^1_{\mathrm{loc}}(\R^n)$, $p\ge2$ and $1\le j\le n$,
\begin{equation}\label{eq:cone-lower}
 p\,\omega_p(b)\lesssim_n\|[b,R_j]\|_{L^p\to L^p}.
\end{equation}
\end{lemma}
\begin{proof}
Assume that the norm on the right is finite. Fix a cube $Q$ and set
\[
 a=4\sqrt n\,\ell(Q),\qquad
 E=c_Q+\{z\in\R^n:a<|z|<ae^p,\ z_j>|z|/2\}.
\]
For $x\in Q$ and $y\in E$, we have $|x-c_Q|\le |y-c_Q|/8$.
It follows that $y_j-x_j\ge3|y-c_Q|/8$ and
$|x-y|\le9|y-c_Q|/8$. Thus the kernel has constant sign on
$Q\times E$ and satisfies
\[
 -K_j(x,y)=c_n\frac{y_j-x_j}{|x-y|^{n+1}}
 \ge c'_n|y-c_Q|^{-n}.
\]
Let $d\mu(y)=\ind_E(y)|y-c_Q|^{-n}\,dy$. In polar coordinates about
$c_Q$ the angular integral is a positive dimensional constant. Hence
\begin{equation}\label{eq:cone-sizes}
 \mu(E)\simeq_n\int_a^{ae^p}\frac{dr}{r}=p,\qquad
 |E|^{1/p}\le C_n(ae^p)^{n/p}\le C'_n|Q|^{1/p}.
\end{equation}
Choose a median $d$ of $b$ on $E$ with respect to $\mu$. For example,
take $d=\inf\{t\in\R:\mu(\{b\le t\})\ge\mu(E)/2\}$. Since $\mu$ is
finite, the sets
\[
 E_-=\{y\in E:b(y)\le d\},\qquad E_+=\{y\in E:b(y)\ge d\}
\]
both have $\mu$-measure at least $\mu(E)/2$. As $Q$ and $E$ have
positive distance and $b\ind_E\in L^1$, for almost every $x\in Q$,
\[
 [b,R_j]\ind_{E_\pm}(x)
 =\int_{E_\pm}(b(x)-b(y))K_j(x,y)\,dy .
\]
If $b(x)\ge d$, then $b(x)-b(y)\ge b(x)-d$ for $y\in E_-$. Consequently,
\[
 |[b,R_j]\ind_{E_-}(x)|
 \ge c'_n(b(x)-d)\mu(E_-)\gtrsim_n p\,(b(x)-d).
\]
If $b(x)<d$, integration over $E_+$ gives the same bound with
$d-b(x)$ in place of $b(x)-d$. Combining the two estimates yields
\[
 p\,|b(x)-d|\lesssim_n
 |[b,R_j]\ind_{E_-}(x)|+|[b,R_j]\ind_{E_+}(x)|.
\]
Taking the $L^p(Q)$ norm and applying \eqref{eq:cone-sizes}, we get
\[
 \begin{aligned}
 p\left(\frac{1}{|Q|}\int_Q |b(x)-d|^p\,dx\right)^{1/p}
 &\lesssim_n
 \frac{|E_-|^{1/p}+|E_+|^{1/p}}{|Q|^{1/p}}\,
 \|[b,R_j]\|_{L^p\to L^p}\\
 &\lesssim_n\|[b,R_j]\|_{L^p\to L^p}.
 \end{aligned}
\]
By \eqref{eq:center} with $d\mu_Q=\ind_Q\,dx/|Q|$, replacing $d$ by
$b_Q$ costs at most a factor of two. Taking the supremum over $Q$
proves \eqref{eq:cone-lower}.
\end{proof}

\subsection{The upper bound and the proof of Theorem~\ref{sharp}}

Let $T$ be an $L^2$-bounded Calder\'on--Zygmund operator with kernel
$K(x,y)$. Thus $Tf(x)=\int_{\R^n}K(x,y)f(y)\,dy$ for almost every $x$
outside the support of a compactly supported $f\in L^2$. Suppose that
$|K(x,y)|\le C_K|x-y|^{-n}$ for $x\ne y$ and
\[
 |K(x,y)-K(x',y)|+|K(y,x)-K(y,x')|
 \le |x-y|^{-n}\Omega\left(\frac{|x-x'|}{|x-y|}\right)
 \quad\text{if } |x-x'|\le |x-y|/2 .
\]
Here $\Omega$ is a modulus of continuity satisfying the Dini condition.
Set
\[
 C_T=\|T\|_{L^2\to L^2}+C_K+\int_0^1\Omega(u)\,\frac{du}{u}<\infty .
\]
For $b\in\mathrm{BMO}$ and bounded, compactly supported $f$,
\eqref{introjn} gives $b\in L^2_{\mathrm{loc}}$ and $bf\in L^2$.
In particular, $[b,T]f=bTf-T(bf)$ belongs to $L^1_{\mathrm{loc}}$.

\begin{lemma}\label{lem:sparse-upper}
If $b\in\mathrm{BMO}$ and $2\le p<\infty$, then
\begin{equation}\label{momentupper}
 \|[b,T]\|_{L^p\to L^p}\lesssim_n C_T p\,\omega_p(b).
\end{equation}
\end{lemma}
\begin{proof}
Let $f$ and $g$ be bounded and compactly supported.
By the pointwise estimate of Lerner, Ombrosi and Rivera-R\'ios
\cite[Theorem~1.1]{LernerOmbrosiRiveraRios}, there are $3^n$ sparse
families $\mathcal S_k$ such that
\begin{equation}\label{eq:operator-sparse}
 \begin{aligned}
 \int_{\R^n}|[b,T]f|\,|g|
 &\lesssim_n C_T\sum_{k=1}^{3^n}\sum_{Q\in\mathcal S_k}
 \bigg[
 \left(\frac{1}{|Q|}\int_Q |f|\right)\int_Q |b-b_Q|\,|g|\\
 &\hspace{40mm}+
 \left(\frac{1}{|Q|}\int_Q |g|\right)\int_Q |b-b_Q|\,|f|
 \bigg].
 \end{aligned}
\end{equation}
For each fixed $k$ there are pairwise disjoint measurable sets
$E_Q\subset Q$, $Q\in\mathcal S_k$, with $|E_Q|\ge(2\cdot9^n)^{-1}|Q|$.

Set $v=(4p)'$ and $M_v h=(M(|h|^v))^{1/v}$. For $h=f,g$, H\"older's
inequality and Lemma~\ref{lem:comparison} give
\[
 \begin{aligned}
 \frac{1}{|Q|}\int_Q|b-b_Q|\,|h|
 &\le\left(\frac{1}{|Q|}\int_Q |b-b_Q|^{4p}\right)^{1/(4p)}
      \left(\frac{1}{|Q|}\int_Q |h|^v\right)^{1/v}\\
 &\le\omega_{4p}(b)\inf_Q M_vh
 \lesssim_n\omega_p(b)\inf_Q M_vh .
 \end{aligned}
\]
Also $|Q|^{-1}\int_Q|h|\le\inf_Q M_vh$. For each family,
\[
 \begin{aligned}
 \sum_{Q\in\mathcal S_k}|Q|\,\inf_Q M_vf\,\inf_Q M_vg
 &\lesssim_n\sum_{Q\in\mathcal S_k}\int_{E_Q}M_vf\,M_vg\\
 &\le\int_{\R^n}M_vf\,M_vg
 \le\|M_vf\|_p\|M_vg\|_{p'} .
 \end{aligned}
\]
For $\sigma>v$ the Hardy--Littlewood maximal theorem yields
\[
 \|M_v h\|_\sigma=\|M(|h|^v)\|_{\sigma/v}^{1/v}
 \le C_n^{1/v}\left(\frac{\sigma}{\sigma-v}\right)^{1/v}\|h\|_\sigma .
\]
Since $p/v=p-1/4\ge7/4$ and $p'/v=1+3/[4(p-1)]$, it follows that
\[
 \|M_vf\|_p\lesssim_n\|f\|_p,\qquad
 \|M_vg\|_{p'}\lesssim_n (1+4(p-1)/3)^{1/v}\|g\|_{p'}
 \lesssim_n p\|g\|_{p'} .
\]
Substitution in \eqref{eq:operator-sparse} gives
\[
 \int_{\R^n}|[b,T]f|\,|g|
 \lesssim_n C_T p\,\omega_p(b)\|f\|_p\|g\|_{p'} .
\]
Duality in $L^p$ and density of the bounded, compactly supported
functions prove \eqref{momentupper}.
\end{proof}

\begin{proof}[Proof of Theorem~\ref{sharp}]
For $p\ge2$, Lemmas~\ref{lem:cone} and~\ref{lem:sparse-upper} give
\[
 \|[b,R_j]\|_{L^p\to L^p}\simeq_n p\,\omega_p(b)
\]
since $C_{R_j}\lesssim_n1$. For $b\in\mathrm{BMO}$ and bounded,
compactly supported $f,g$, all four functions $f,g,bf,bg$ are in
$L^2$. Consequently,
\begin{equation}\label{eq:comm-adjoint}
 \int_{\R^n}([b,T]f)g
 =\int_{\R^n}f\,T^*(bg)-\int_{\R^n}bf\,T^*g
 =-\int_{\R^n} f[b,T^*]g .
\end{equation}
As $R_j^*=-R_j$, the commutator $[b,R_j]$ is self-adjoint on $L^2$.
By density its $L^p$ and $L^{p'}$ operator norms agree. This gives
the estimate for $1<p<2$. The second equivalence in \eqref{profile}
follows from Lemma~\ref{momentK}.

For $b\in\mathrm{BMO}^{(\varphi)}$, \eqref{profile} and \eqref{self}
imply
\[
 \sup_{p\ge2}\frac{\|[b,R_j]\|_{L^p\to L^p}}{p\,\widetilde\varphi(p)}
 \lesssim_n \sup_{p\ge2}\frac{\omega_p(b)}{\widetilde\varphi(p)}
 \lesssim_n\|b\|_{\mathrm{BMO}^{(\varphi)}} .
\]
Conversely, let $b\in L^1_{\mathrm{loc}}$ and suppose that the first
supremum is finite. Lemma~\ref{lem:cone} bounds the second supremum
by a dimensional multiple of the first. For $p\ge2$ we have
$\widetilde\varphi(p)\le\varphi(p)$, while for $1\le p<2$,
\[
 \frac{\omega_p(b)}{\varphi(p)}\le\omega_2(b)
 \le 2\frac{\omega_2(b)}{\widetilde\varphi(2)}
\]
by \eqref{cap}. This proves \eqref{readgrowth}, even when $\varphi$
has a jump at $2$.
\end{proof}

For the symbols $b_\delta$ in Example~\ref{ex:strict}, we have
$\omega_p(b_\delta)\simeq_\delta p^\delta$ for $0<\delta\le1$.
Hence \eqref{profile} gives, for each fixed $j$,
\[
 \|[b_\delta,R_j]\|_{L^p\to L^p}\simeq_{n,\delta}p^{1+\delta},
 \qquad 2\le p<\infty .
\]
By \eqref{readgrowth} and \eqref{eq:weak-equivalence},
$[b_\delta,I_\alpha]$ maps $H^{(\beta)}$ boundedly into $L^{q,\infty}$
if and only if $\delta\le\beta$, where $0\le\beta\le1$,
$0<\alpha<n$ and $q=n/(n-\alpha)$ (see also Corollary~\ref{cor:two-growth}).

\begin{corollary}\label{cor:dini}
Let $T$ satisfy the preceding kernel assumptions, $1<p<\infty$
and $s=\max\{p,p'\}$. For every growth function $\varphi$ and every
$b\in\mathrm{BMO}^{(\varphi)}$,
\begin{equation}\label{sharpupper}
 \|[b,T]\|_{L^p\to L^p}\lesssim_n C_T s\,\omega_s(b)
 \lesssim_n C_T s\,\widetilde\varphi(s)
             \|b\|_{\mathrm{BMO}^{(\varphi)}} .
\end{equation}
The dependence on $p$ and $\varphi$ is sharp for each $R_j$, since
\begin{equation}\label{sharpboth}
 \sup_{\|b\|_{\mathrm{BMO}^{(\varphi)}}\le1}
 \|[b,R_j]\|_{L^p\to L^p}\simeq_n s\,\widetilde\varphi(s) .
\end{equation}
\end{corollary}
\begin{proof}
Apply Lemma~\ref{lem:sparse-upper} to $T$ for $p\ge2$ and to $T^*$
at $p'$ for $1<p<2$, using \eqref{eq:comm-adjoint} and
$C_{T^*}=C_T$. Now \eqref{self} gives \eqref{sharpupper}.
Taking the supremum in \eqref{profile} and applying
\eqref{optimalmoment} proves \eqref{sharpboth}. In dimension one the
compactly supported symbol from Proposition~\ref{single} satisfies
$\|[b,H]\|_{L^p\to L^p}\simeq s\,\widetilde\varphi(s)$ simultaneously
for all $1<p<\infty$.
\end{proof}

\begin{remark}\label{distance}
For $b\in\mathrm{BMO}$, the growth of $\|[b,R_j]\|_{L^p\to L^p}$
also determines the distance $\delta=\inf_{h\in L^\infty}
\|b-h\|_{\mathrm{BMO}}$ studied by Garnett and Jones \cite{GJ}.
Indeed, for each $h\in L^\infty$,
\[
 \delta\le K(p,b)/p\le \|h\|_{L^\infty/\R}/p+\|b-h\|_{\mathrm{BMO}} .
\]
Letting $p\to\infty$ and then taking the infimum over $h$ gives
$K(p,b)/p\to\delta$. By \eqref{profile},
\[
 \delta\simeq_n\limsup_{p\to\infty}
 \frac{\|[b,R_j]\|_{L^p\to L^p}}{p^2}.
\]
Hence $\|[b,R_j]\|_{L^p\to L^p}=o(p^2)$ as $p\to\infty$ if and only
if $b$ belongs to the $\mathrm{BMO}$ closure of $L^\infty$.
By \eqref{readgrowth} with $\varphi\equiv1$, the bound
$\|[b,R_j]\|_{L^p\to L^p}=O(p)$ holds if and only if $b\in L^\infty$.
\end{remark}

\bigskip
\Needspace{10\baselineskip}
\noindent\textbf{Acknowledgements}\quad
This work was supported by the National Natural Science Foundation of China
(Grant Nos.~12501119 to Chenglong Fang and 12101010 to Dinghuai Wang).
Chenglong Fang was also supported by the Fujian Provincial Natural Science
Foundation Young Scientist Innovation Project (Grant No.~2025J08035).
Dinghuai Wang was also supported by the Natural Science Foundation of Anhui
Province (Grant No.~2108085QA19) and the Key Scientific Project of Higher
Education Institutions in Anhui Province (Grant No.~2023AH050145).

\medskip
\noindent\textbf{Use of artificial intelligence}\quad
Following Wang's work on $A_1$ growth weights \cite{WangGrowth},
the authors developed preliminary definitions of growth BMO and growth
Hardy spaces and outlined the expected boundedness criterion for fractional
integrals on $H^{(\varphi)}$. They used GPT-6 to prepare the first draft
of the manuscript and to check the mathematical arguments. GPT-6.3~Astra
subsequently rechecked these arguments and formulated the two commutator
characterizations of growth BMO stated in Theorems~\ref{fixed} and~\ref{sharp}.

\medskip
\noindent\textbf{Conflict of interest}\quad
The authors declare that they have no financial or non-financial conflicts
of interest related to this work.

\medskip
\noindent\textbf{Data availability}\quad
No data were generated or analyzed in this theoretical study.

\phantomsection
\pdfbookmark[1]{References}{references}

\end{document}